%% file: junctions.tex
\documentclass[11pt,a4paper]{amsart}
\usepackage[T1]{fontenc}
\usepackage[utf8]{inputenc}
\usepackage{lmodern}
\usepackage{mathtools,amssymb}
\usepackage[hmargin=2.8cm,vmargin=2.7cm,headheight=10pt,headsep=4mm]{geometry}
\usepackage{microtype,graphicx,etoolbox,needspace,float}
\usepackage{tikz}
\usepackage[unicode,hidelinks,bookmarksnumbered]{hyperref}
\usepackage{orcidlink}
\DeclareRobustCommand{\authororcid}[1]{\,\orcidlink{#1}}

\newcommand{\orcidaddress}[1]{\urladdr{\href{https://orcid.org/#1}{#1}}}
\hypersetup{
  pdftitle={Junction points in the maximum modulus set and Jordan spider's webs},
  pdfauthor={Leticia Pardo-Simón and David J. Sixsmith}
}
\makeatletter
\patchcmd{\@maketitle}{\topskip42\p@}{\topskip26\p@}{}{}
\patchcmd{\@maketitle}{\dimen@34\p@}{\dimen@22\p@}{}{}
\makeatother

\newcommand{\C}{\mathbb C}
\newcommand{\R}{\mathbb R}

\newcommand{\M}{\mathcal M}
\newcommand{\LP}{\mathcal{LP}}
\DeclareMathOperator{\sgn}{sgn}
\renewcommand{\Re}{\operatorname{Re}}
\renewcommand{\Im}{\operatorname{Im}}
\numberwithin{equation}{section}
\newtheorem{theorem}{Theorem}[section]
\newtheorem{lemma}[theorem]{Lemma}
\newtheorem{proposition}[theorem]{Proposition}
\newtheorem{corollary}[theorem]{Corollary}
\theoremstyle{definition}
\newtheorem{definition}[theorem]{Definition}
\newtheorem{example}[theorem]{Example}
\newtheorem{remark}[theorem]{Remark}
\title[Junction points and Jordan spider's webs]{Junction points in the maximum modulus set\\
and Jordan spider's webs}
\author[L. Pardo-Simón]{Leticia Pardo-Simón\authororcid{0000-0003-4039-5556}}
\address{Departament de Matemàtiques i Informàtica, Universitat de Barcelona, Spain; Centre de Recerca Matemàtica, Bellaterra, Catalonia, Spain}
\email{lpardosimon@ub.edu}
\orcidaddress{0000-0003-4039-5556}
\author[D. J. Sixsmith]{David J. Sixsmith\authororcid{0000-0002-3543-6969}}
\address{School of Mathematics and Statistics, The Open University, Milton Keynes MK7 6AA, UK}
\email{david.sixsmith@open.ac.uk}
\orcidaddress{0000-0002-3543-6969}
\subjclass[2020]{37F10, 30D15 (primary), 30C15 (secondary)}
\keywords{maximum modulus set, junction points, fast escaping set, Jordan spider's web}
\thanks{This work was partially supported by the project PID2023-147252NB-I00,
funded by MICIU/\allowbreak AEI/\allowbreak 10.13039/501100011033 and by FEDER, EU, and
by the Spanish State Research Agency through the Severo Ochoa and María de
Maeztu Programme for Centres and Units of Excellence in R\&D (CEX2020-001084-M).
The first author is a Serra Húnter fellow.}

\begin{document}
\input{introduction}
\input{sec2}
\input{sec3}
\input{sec4}
\input{sec5}
\input{sec6}
\input{references}

\end{document}

%% file: introduction.tex
\begin{abstract}
We study junction points, where distinct maximum curves of an entire
function meet. We obtain the sharp bound \(2d-2\) for
the number of junction points of a non-monomial polynomial of degree
\(d\) and characterise junction points in the Laguerre--Pólya class.
Moreover, we construct a transcendental entire function of order zero
whose escaping set is a Jordan spider's web, although all its Fatou
components are simply connected. Its Julia set contains an escaping
orbit consisting entirely of junction points.
\end{abstract}

\maketitle

\flushbottom
\section{Introduction}\label{sec:introduction}

Suppose that \(f\) is a non-zero entire function. The \emph{maximum modulus}
is defined by
\[
  M(r,f):=\max_{|z|=r}|f(z)|,\qquad r\ge0.
\]
We use the notation of \cite[(3.1)]{Six15} for the \emph{maximum modulus set}
\[
  \M(f):=\{z\in\C:|f(z)|=M(|z|,f)\}.
\]
We call its points the \emph{maximum points} of \(f\).
For a monomial, \(\M(f)=\C\) and every regular analytic arc consists
of maximum points. We exclude monomials throughout.
Blumenthal \cite{Blu07} showed that
\(\M(f)\) is then a countable union of curves, closed in \(\C\) and
analytic except possibly at their endpoints. These \emph{maximum curves}
may reduce to isolated points \cite{Tyl00,PSS22}.
We call a regular analytic arc contained in \(\M(f)\) a \emph{maximum arc}.
A \emph{maximum half-arc} at \(a\) is the germ at \(a\) of a maximum
arc ending there.

Blumenthal \cite[\S6]{Blu07} distinguished two kinds of exceptional
radii. In the first case, maximum curves from inside and outside a
circle meet on it. In the second case, a new maximum curve
begins without meeting the preceding curves. Such \emph{discontinuities} were
studied by Hardy \cite{Har09}, Jassim and London \cite{JL86}, Tyler
\cite{Tyl00} and in \cite{PS20,PSS22}.

Motivated by the first case, we call a point \(a\in\M(f)\setminus\{0\}\)
a \emph{junction point} of \(f\) if two maximum arcs end at \(a\) with
distinct analytic continuations through \(a\).

Blumenthal \cite[\S10]{Blu07} gave examples of quadratic polynomials with two junction points.
Apart from these, very few explicit examples seem to have been recorded
in the literature. We begin by asking how many junction points a
polynomial of a given degree can have. Conversely, for each positive
integer \(n\), we determine the least degree \(D(n)\) of a polynomial
with exactly \(n\) junction points.

\begin{figure}[H]
\centering
\includegraphics[width=\linewidth]{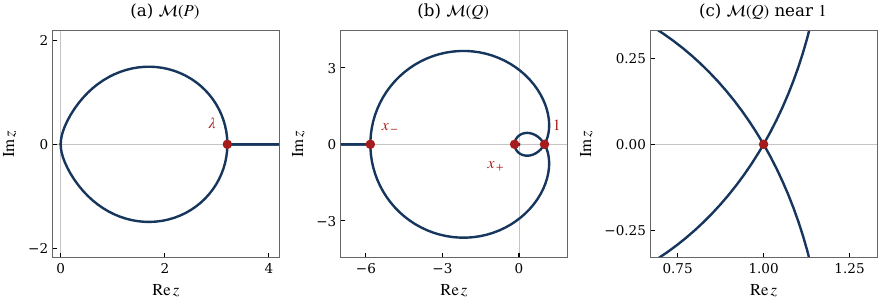}
\caption[Maximum modulus sets of the cubics \(P\) and \(Q\)]{Maximum modulus sets of the cubics \(P(z)=1-z^2-z^3\) and
\(Q(z)=1-9z-9z^2+z^3\). Junction points are marked by dots.
In (a), \(\lambda\) is the unique positive zero of \(h_P'\), given by
\(\lambda^3-9\lambda-4=0\) (Proposition~\ref{prop:cubic}).
In (b),
\(x_\pm=-3\pm2\sqrt2\) have three maximum half-arcs and \(1\) has four
(Example~\ref{ex:Q}). The real intervals \((-\infty,x_-]\) and
\([x_+,0]\) lie in \(\M(Q)\). Panel (c) enlarges the crossing at \(1\).}
\label{fig:cubics}
\end{figure}

\Needspace{8\baselineskip}
\begin{theorem}\label{thm:poly}
\textup{(i)} A non-monomial polynomial of degree \(d\) has at most
\(2d-2\) junction points, and this bound is attained in every degree \(d\ge2\).

\smallskip
\noindent\textup{(ii)} The least degree \(D(n)\) of a polynomial with exactly
\(n\) junction points satisfies
\[
  D(1)=3,\qquad D(n)=\left\lceil\frac n2\right\rceil+1\quad(n\ge2).
\]
For every \(n\ge1\), a real polynomial with distinct non-zero real zeros
attains the minimum.
\end{theorem}
\begingroup\setlength{\parskip}{0pt plus 2pt}
The exceptional case \(D(1)=3\) arises because a quadratic with a junction
point has exactly two (see Lemma~\ref{lem:quadratic}). A simple explicit
family realising every positive number of junction points is
\[
  p_n(z):=1-z^{2n}-z^{3n},\qquad n\ge1.
\]
The polynomial \(p_n\) has exactly \(n\) junction points
(Corollary~\ref{cor:pn}). Its degree \(3n\) is minimal only for \(n=1\).
See Figure~\ref{fig:cubics}(a) for the case \(n=1\).

Write \(f(z)=z^\nu f_0(z)\), where \(f_0(0)\ne0\) and \(\nu\ge0\)
is the order of vanishing of \(f\) at the origin. Multiplying the
logarithmic derivative of \(f\) by \(z\) gives the meromorphic function
\begin{equation}\label{eq:h}
  h_f(z):=\frac{zf'(z)}{f(z)}=\nu+\frac{zf_0'(z)}{f_0(z)}.
\end{equation}
The second expression shows that \(h_f\) is holomorphic at the origin
and \(h_f(0)=\nu\). In particular, \(h_f(0)=0\) if \(f(0)\ne0\).

By Proposition~\ref{prop:level}, every junction point \(a\) of \(f\)
is a critical point of \(h_f\), so \(h_f'(a)=0\).
If \(k\) is the local degree of \(h_f\)
at \(a\), the angles between maximum half-arcs at \(a\) are integer
multiples of \(\pi/k\). At the origin, Hayman's result gives multiples
of \(2\pi/k\), where \(k\) is now the order of the zero of
\(f_0-f_0(0)\) at \(0\) \cite[Theorem~I(iii)]{Hay51}
(see also \cite[Theorem~1.4]{EPS21}).

For a polynomial \(p\) of degree \(d\), the numerator of \(h_p'\) has degree at most
\(2d-2\), giving the bound in Theorem~\ref{thm:poly}(i).
We attain this bound and the minimum degree \(D(n)\)
using real polynomials with only real zeros. For these polynomials
we can determine the number of junction points by counting the
distinct real zeros of \(h_p'\) away from the origin.

This holds more generally in the \emph{Laguerre--Pólya class} \(\LP\),
which consists of the non-zero locally uniform limits of real
polynomials with only real zeros. It includes, for instance, \(e^z\),
\(e^{-z^2}\), \(\sin z\) and \(\cos z\). We recall its canonical product
representation in Section~\ref{sec:real}. As the following description
of \(\M(f)\) shows, for a non-monomial \(f\in\LP\) and a non-zero real
point \(x\), the condition \(h_f'(x)=0\) is also sufficient for \(x\)
to be a junction point of \(f\).

\begin{theorem}\label{thm:LP}
Suppose that \(f\in\LP\) is non-monomial. Then \(\M(f)\) is connected, and
every circle of positive radius centred at the origin meets \(\M(f)\) in
either one real point or two conjugate non-real points.

A non-zero point \(x\in\C\) is a junction point of \(f\) if and only if
\(x\in\R\) and \(h_f'(x)=0\). Every such zero of \(h_f'\) is simple
or double. At a simple zero there are three maximum half-arcs, one real
and two perpendicular to the real axis. At a double zero two maximum
arcs cross at an angle of \(\pi/3\), giving four maximum half-arcs.
\end{theorem}

For \(f\in\LP\), conjugate points on a circle have the same modulus
under \(f\). Thus, for fixed \(r>0\), we can regard
\(\log|f(re^{i\theta})|^2\) as a function of \(\cos\theta\).
The key observation is that this function is strictly concave wherever
it is finite, unless \(f(z)=Cz^\nu e^{\alpha z}\) with
\(C,\alpha\in\R\setminus\{0\}\). In either case all maximum points on
the circle have the same value of \(\cos\theta\). The cubic
\(Q(z)=1-9z-9z^2+z^3\) in Figure~\ref{fig:cubics}(b) has junction
points with three and with four maximum half-arcs.
For general entire functions, the number of maximum points on a circle
can be unbounded as the radius increases, even for functions of finite
order \cite[Theorem~1.1]{PS26}.

The construction used to prove sharpness in Theorem~\ref{thm:poly}(i)
also gives transcendental entire functions with infinitely many
junction points. Recall that the order of \(f\) is
\[
  \rho(f):=\limsup_{r\to\infty}\frac{\log\log M(r,f)}{\log r}.
\]

\Needspace*{8\baselineskip}\endgroup
\raggedbottom \begin{example}\label{ex:F}
The function
\[
  F(z):=\prod_{j=0}^\infty\left(1-\frac{z}{(-100)^j}\right)
\]
belongs to \(\LP\) and is transcendental of order zero. For each
\(j\ge0\), it has exactly two junction points with moduli in
\((2\cdot100^j,50\cdot100^j)\), one positive and one negative.
Each has three maximum half-arcs, and there are no other junction points.
\end{example}

\begin{figure}[H]
\centering
\includegraphics[width=\linewidth]{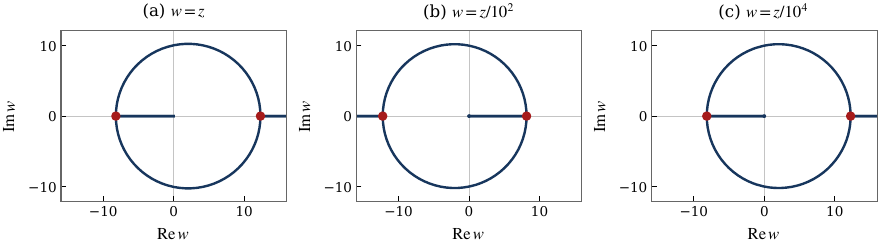}
\caption[The maximum modulus set of \(F\) on three scales]{The maximum modulus set of \(F\) from Example~\ref{ex:F}
in the coordinates \(w=z\), \(w=z/10^2\) and \(w=z/10^4\).
The dots mark both junction points with moduli in
\((2\cdot100^j,50\cdot100^j)\), for \(j=0,1,2\), respectively.
The changes of scale reflect the identity \(F(-100z)=(1+100z)F(z)\).
In (b) and (c) the parts of smaller modulus are compressed near the origin.}
\label{fig:infinite}
\end{figure}

Figure~\ref{fig:infinite} shows \(\M(F)\) on three different scales.

We now turn to iteration. In Section~\ref{subsec:orbit} we construct
a transcendental entire function with an escaping orbit consisting
entirely of junction points. For background on transcendental dynamics,
see the surveys \cite{Ber93,Sch10,Six18,BR25}. Let \(f\) be a
transcendental entire function with Julia set \(J(f)\) and Fatou set
\(F(f)\). We write \(f^n\)
for its \(n\)th iterate and \(M^n(r,f)\) for the \(n\)th iterate of
\(M(r,f)\) with respect to \(r\). The \emph{escaping set} of \(f\) is
\[
  I(f):=\{z\in\C:f^n(z)\to\infty\text{ as }n\to\infty\}.
\]
Since \(|f(w)|\le M(|w|,f)\) and \(M(\cdot,f)\) is strictly increasing,
\begin{equation}\label{eq:orbitbound}
  |f^n(z)|\le M^n(|z|,f),\qquad n\ge1,
\end{equation}
with equality for every \(n\) if and only if the whole orbit of \(z\)
lies in \(\M(f)\). In this sense, orbits that remain in \(\M(f)\)
grow as fast as the maximum modulus allows.

Choose \(R>0\) such that \(M(r,f)>r\) for \(r\ge R\), and put \(R_n:=M^n(R,f)\).
Bergweiler and Hinkkanen \cite{BH99} introduced the \emph{fast escaping
set} \(A(f)\). In the formulation of Rippon and Stallard \cite{RS12},
it consists of the points that eventually enter \(A_R(f)\), where for
each \(r\ge R\) we put
\[
  A_r(f):=\{z\in\C:|f^n(z)|\ge M^n(r,f)\text{ for all }n\ge0\}.
\]

Rippon and Stallard \cite{RS12} introduced the notion of a
\emph{spider's web}. A connected set \(E\subset\C\) is a spider's web
if there is an increasing sequence of bounded simply connected domains
\(G_n\) with \(\partial G_n\subset E\) and \(\bigcup_n G_n=\C\).
Following \cite{BR25}, we call \(E\) a \emph{Jordan spider's web} if the
\(G_n\) can be chosen to be Jordan domains.

Rippon and Stallard \cite[Theorems~1.4 and~1.5]{RS12} showed that if
\(\C\setminus A_R(f)\) has a bounded component, then \(A_R(f)\),
\(A(f)\) and \(I(f)\) are spider's webs and all Fatou components are
bounded. For the spider's web \(A_R(f)\) we can take \(G_n\) to be
the \emph{fundamental hole}
\(H_n\), the component of \(\C\setminus A_{R_n}(f)\) containing the
origin. Its boundary \(L_n:=\partial H_n\) is the corresponding
\emph{fundamental loop} \cite[Lemma~7.2]{RS12}. Spider's webs occur for many
functions of small growth \cite[\S7.4]{BR25}. Much less is known about
the shape of the fundamental loops.

The second author showed that each fundamental loop lies entirely in
the Fatou set or entirely in the Julia set. If a multiply connected Fatou
component surrounds the origin and is sufficiently far from it, then
it contains fundamental loops for a range of radii \(R\). These loops
are analytic Jordan curves on which a harmonic function measuring the
relative rate of escape is constant \cite[Theorems~1.1--1.3]{Six13}.
Whenever \(f\) has a multiply connected Fatou component \(U\), the set
\(I(f)\) is a Jordan spider's web. Indeed, \(I(f)\) is connected and,
for all large \(k\), \(f^k(U)\subset I(f)\) contains a circle centred at
the origin whose radius tends to infinity with \(k\)
\cite[Lemmas~4.3 and~4.5, Corollary~6.1]{RS12}.
When all Fatou components are simply connected,
every fundamental loop lies in \(J(f)\) \cite[Lemma~7.2(f)]{RS12}.

The maximum modulus set enters through the points where \(L_n\)
meets the circle \(|z|=R_n\). Since \(H_n\) contains the open disc bounded by
this circle \cite[Lemma~7.2(a)]{RS12}, any such point is a point of
minimum modulus on \(L_n\).
A point \(a\) with \(|a|=R_n\) belongs to \(L_n\) if and only if it
belongs to \(A_{R_n}(f)\). In that case, by \eqref{eq:orbitbound},
\[
  R_{n+k}\le |f^k(a)|\le M^k(R_n,f)=R_{n+k},\qquad k\ge0.
\]
Thus \(L_n\) meets the circle of radius \(R_n\) exactly at those points
of the circle whose orbits remain in \(\M(f)\). Moreover, each
\(f^k(a)\) is a point of minimum modulus on \(L_{n+k}\).

\Needspace{11\baselineskip}
For \(f\in\LP\), the way \(A_R(f)\) approaches the circle \(|z|=R\)
can tell us more about the orbit. Fix \(a\in A_R(f)\) with \(|a|=R\)
and write \(z=ae^{s+i\theta}\). For each \(m\ge1\), the set
\(\{z:|f^m(z)|\ge R_m\}\) contains \(A_R(f)\) and its boundary near
\(a\) is an analytic graph \(s=b(\theta)\). Proposition~\ref{prop:contact}
shows that the first non-zero term of \(b\) is quadratic unless
\(a,f(a),\ldots,f^{m-1}(a)\) are all junction points of \(f\), in which
case it is quartic. This second case occurs if and only if \(a\) is a
junction point of \(f^m\). Thus the whole orbit of \(a\) consists of
junction points of \(f\) if and only if \(a\) is a junction point of
every iterate \(f^m\), \(m\ge1\).

\Needspace{9\baselineskip}
Corollary~\ref{cor:flat} gives a geometric condition for such an orbit.
If \(|z|-R=o(|z-a|^2)\) along a sequence in \(A_R(f)\setminus\{a\}\)
tending to \(a\), then every point of the orbit of \(a\) is a junction
point of \(f\). In particular, if \(a\in L_n\) and \(|a|=R_n\), the same
conclusion holds if
\[
  \liminf_{\substack{z\to a\\ z\in L_n\setminus\{a\}}}
  \frac{|z|-R_n}{|z-a|^2}=0.
\]

In the discussion preceding Question~7.51, Bergweiler and Rempe
\cite[\S7.4]{BR25} noted that they knew of no example of a Jordan
spider's web escaping set in the absence of multiply connected Fatou
components. Our main dynamical result supplies such an example.
The four cases posed in Question~7.51 itself are not addressed here.

\begin{theorem}\label{thm:web}
There exist \(R>0\) and a transcendental entire function \(f\in\LP\)
of order zero such that \(f\) has a real attracting fixed point, all
its Fatou components are simply connected and the following hold.
\begin{enumerate}
\item[\textup{(a)}] The sets \(A_R(f)\), \(A(f)\), \(I(f)\), \(J(f)\)
and the intersections of the first three with \(J(f)\) are Jordan spider's webs.
\item[\textup{(b)}] Each fundamental loop \(L_n\) is a regular \(C^1\)
Jordan curve in \(J(f)\). Its unique point of minimum modulus is
\(x_n:=M^n(R,f)\).
\item[\textup{(c)}] Each \(x_n\) is a junction point of \(f\) with three
maximum half-arcs, and \(f(x_n)=x_{n+1}\).
\item[\textup{(d)}] Each of the two non-real maximum half-arcs at \(x_n\)
meets \(L_n\) infinitely often in every neighbourhood of \(x_n\).
No non-degenerate subarc of \(L_n\) admits a regular \(C^2\) parametrisation.
\end{enumerate}
\end{theorem}

Near the circle of radius \(x_n\), \(f\) is close to a constant multiple
of \(z^{d_n}\), where the integers \(d_n\) grow rapidly. This allows us to
obtain the \(C^1\) Jordan curves \(L_n\) by pulling back circles. For
constructions of \(C^1\) Jordan curves in Julia sets of functions with
multiply connected wandering domains, see \cite{Bis18,BL25}.

Finally, we describe the \emph{maximally fast escaping points} on the
fundamental loops \(L_n\) in Theorem~\ref{thm:web}.
A point of \(A(f)\) escapes maximally fast if its orbit eventually
remains in \(\M(f)\). We denote the set of all such points by \(A'(f)\).
The second author showed in \cite[Theorems~1 and~3(d)]{Six15} that \(A'(f)\) lies in a
countable union of curves, analytic except possibly at their endpoints,
and is dense in \(J(f)\) whenever it meets \(J(f)\).
For these loops, Corollary~\ref{cor:maximal} gives
\[
  A'(f)\cap L_n=\{z\in L_n:f^m(z)=x_{n+m}\text{ for some }m\ge0\}.
\]
Thus a point of \(L_n\) escapes maximally fast if and only if it eventually
lands on the orbit of junction points. These points form a countable
dense subset of \(L_n\). At each such point, an iterate of \(f\) is
locally conformal and maps a neighbourhood in \(L_n\) onto a
neighbourhood of some \(x_j\) in \(L_j\). The failure of \(C^2\)
regularity at the \(x_j\) therefore rules out any regular \(C^2\) subarc.

\smallskip
\noindent\textbf{Structure of the paper.}
Section~\ref{sec:general} gives the upper bound in Theorem~\ref{thm:poly}.
We prove Theorem~\ref{thm:LP} in Section~\ref{sec:real} and use it in
Section~\ref{sec:polynomials} to complete the proof of Theorem~\ref{thm:poly}.
In Section~\ref{sec:infinite} we verify the claims of Example~\ref{ex:F} and construct
the orbit in Theorem~\ref{thm:web}. Section~\ref{sec:dynamics} deals with
the fundamental loops and completes the proof.

\flushbottom

%% file: sec2.tex
\section{Junction points and general properties}\label{sec:general}

As in the introduction, let \(f\) be a non-monomial entire function
and write \(f(z)=z^\nu f_0(z)\), where \(f_0(0)\ne0\).
Since \(z^\nu\) has constant modulus on each circle centred at the origin,
\[
  \M(f)=\M(f_0),\qquad h_f=\nu+h_{f_0},\qquad h_f'=h_{f_0}'.
\]
We may therefore assume that \(f(0)\ne0\) when studying \(\M(f)\) alone.
Removing \(z^\nu\) may change the maximum modulus sets of the iterates.
We retain this factor when estimating the degree of a polynomial.

\begin{definition}\label{def:stationary}
The \emph{stationary set} of \(f\) is \(L(f):=h_f^{-1}(\R)\), where
\(h_f\) is defined in \eqref{eq:h}.
The curves forming \(L(f)\) away from the origin are called
\emph{beta curves} in \cite[Definition~2.3]{HTW13}.
\end{definition}

For \(z=re^{i\theta}\ne0\) with \(f(z)\ne0\), we have
\begin{equation}\label{eq:angular}
  \partial_\theta\log|f(re^{i\theta})|^2=-2\Im h_f(z).
\end{equation}
Thus \(z\in L(f)\) if and only if \(\theta\) is a stationary point of
\(\varphi\mapsto\log|f(re^{i\varphi})|^2\).
The zeros of \(f\) away from the origin are simple poles of \(h_f\)
and hence do not belong to \(L(f)\).

\Needspace{6\baselineskip}
\begin{proposition}\label{prop:level}
For a non-monomial entire function \(f\), the following hold.
\begin{enumerate}
\item We have \(\M(f)\subset L(f)\).
\item Suppose that \(a\in L(f)\setminus\{0\}\), and let \(k\) be the local
degree of \(h_f\) at \(a\). Near \(a\), the set \(L(f)\) consists of \(k\)
regular analytic curves meeting only at \(a\), with successive tangent
rays at \(a\) separated by \(\pi/k\).
Near \(a\), every maximum arc ending at \(a\) lies on one of these
curves, as does its analytic continuation.
\item If \(a\) is a junction point of \(f\), then \(h_f(a)\in\R\) and \(h_f'(a)=0\).
The angles between maximum half-arcs at \(a\) are integer multiples
of \(\pi/k\), where \(k\ge2\) is as in part (2).
\end{enumerate}
\end{proposition}

\begin{proof}
At a non-zero maximum point \(z\), we have \(f(z)\ne0\) and the
angular derivative vanishes, so \(z\in L(f)\) by \eqref{eq:angular}. Also
\(h_f(0)=\nu\in\R\), which proves (1).

The function \(h_f\) is non-constant. Otherwise \(zf'(z)=cf(z)\) for
some constant \(c\), and comparison of Taylor coefficients would make
\(f\) a monomial. For part (2), write
\[
  h_f(z)-h_f(a)=(z-a)^ku(z),\qquad u(a)\ne0.
\]
On a sufficiently small disc about \(a\), choose a holomorphic \(k\)th
root of \(u\). The coordinate \(w(z):=(z-a)u(z)^{1/k}\) is conformal at
\(a\), and \(h_f(z)=h_f(a)+w(z)^k\). Since \(h_f(a)\) is real, \(L(f)\)
is the inverse image under \(w\) of the \(k\) lines on which
\(\Im(w^k)=0\). Their \(2k\) half-lines have successive arguments differing
by \(\pi/k\). Conformality gives the asserted analytic curves and tangent
directions.

By (1), every maximum half-arc at \(a\) lies on one of these curves,
which meet only at \(a\). Uniqueness of analytic continuation gives (2).
Every junction point \(a\) belongs to \(\M(f)\subset L(f)\).
By definition its maximum half-arcs lie on at least two of these curves,
so \(k\ge2\) and \(h_f'(a)=0\). The tangent directions in (2) give (3).
\end{proof}

Every junction point of \(f\) is therefore a branch point of the
stationary set \(L(f)\). A branch point of \(L(f)\) need not even
belong to \(\M(f)\), as the cubic in Proposition~\ref{prop:cubic} shows.
See also Tyler \cite{Tyl00} for a
necessary condition for two maximum curves to intersect.
Under the hypotheses of Theorem~\ref{thm:concavity}, every non-zero
real critical point of \(h_f\) is a junction point of \(f\).
Near such a point, Lemma~\ref{lem:local} decides which stationary
points are global maxima on their circles.

Counting the zeros of \(h_p'\) with multiplicity gives the following
refinement of the upper bound in Theorem~\ref{thm:poly}(i).

\Needspace{5\baselineskip}
\begin{proposition}\label{prop:bound}
Suppose that \(p\) is a non-monomial polynomial with \(s\) distinct zeros
away from the origin. Let \(b_1,\ldots,b_N\) be distinct junction points
of \(p\), and let \(k_j\) be the local degree of \(h_p\) at \(b_j\).
Then
\[
  2\le k_j\le s,\qquad \sum_{j=1}^N(k_j-1)\le 2s-2.
\]
In particular, a non-monomial polynomial of degree
\(d\) has at most \(2d-2\) junction points.
\end{proposition}

\begin{proof}
Write
\[
  p(z)=Cz^\nu\prod_{j=1}^s(z-a_j)^{\nu_j},
\]
where the \(a_j\) are distinct and different from the origin.
Logarithmic differentiation gives
\[
  h_p(z)=\nu+\sum_{j=1}^s\frac{\nu_j z}{z-a_j},\qquad
  h_p'(z)=-\sum_{j=1}^s\frac{\nu_j a_j}{(z-a_j)^2}.
\]
Over the common denominator \(\prod_{j=1}^s(z-a_j)^2\), the derivative has
a numerator of degree at most \(2s-2\), with coefficient
\(-\sum_{j=1}^s\nu_j a_j\) at \(z^{2s-2}\). This numerator is not identically
zero, since \(p\) is not a monomial. Each junction point \(b_j\) is a
non-zero maximum point, so \(p(b_j)\ne0\). Hence by
Proposition~\ref{prop:level} it contributes a zero of multiplicity \(k_j-1\ge1\)
to this numerator. Summing gives the weighted bound, and \(s\le d\)
gives the bound \(2d-2\).

The function \(h_p\) has \(s\) simple poles with non-zero residues and is
finite at infinity, so its degree as a rational map is \(s\). Its local
degree is therefore at most \(s\), giving \(k_j\le s\).
\end{proof}

\Needspace{8\baselineskip}
We shall use the following observation to pass from \(p_1\) to \(p_n\)
in Corollary~\ref{cor:pn}.

\begin{proposition}\label{prop:composition}
Suppose that \(f\) is a non-monomial entire function, \(\alpha,\beta\in\C\setminus\{0\}\), and
\(m\ge0\), \(k,\ell\ge1\) are integers. If
\(g(z)=\alpha z^m[f(\beta z^k)]^\ell\), then
\[
  \M(g)=\{z:\beta z^k\in\M(f)\}.
\]
The junction points of \(g\) are the preimages of the junction points
of \(f\) under \(z\mapsto\beta z^k\), with \(k\) preimages for each.
\end{proposition}

\begin{proof}
The identity is clear at \(0\) and holds on each circle \(|z|=r>0\) because
\(\varphi(z):=\beta z^k\) maps the circle onto \(|w|=|\beta|r^k\) and
\(|g(z)|=|\alpha|r^m|f(\varphi(z))|^\ell\) there.
Each non-zero point has \(k\) preimages under \(\varphi\), and at each
of them \(\varphi\) is conformal, so maximum arcs and distinct analytic
continuations correspond in both directions.
\end{proof}

%% file: sec3.tex
\section{Maximum modulus sets of real entire functions}\label{sec:real}

\subsection{Concavity on circles}
Suppose that \(f\) is real entire, that is, \(f(\overline z)=\overline{f(z)}\) for all \(z\in\C\). On the circle \(|z|=r\), conjugate points have the same modulus under \(f\). We may therefore write
\begin{equation}\label{eq:phi}
\Phi_r(c):=\log|f(re^{i\theta})|^2,\qquad c=\cos\theta,\quad -1\le c\le 1.
\end{equation}
If \(f(re^{i\theta})=0\), then \(\Phi_r(c)=-\infty\). For \(\xi=\pm1\)
with \(f(\xi r)\ne0\), the function \(\theta\mapsto\log|f(\xi re^{i\theta})|^2\)
is even and real analytic near zero, hence analytic in \(\theta^2\).
Since \(1-\cos\theta\) is an analytic function of \(\theta^2\) with
derivative \(1/2\) at zero, \(\Phi_r\) extends real analytically across
\(\xi\). All endpoint derivatives refer to this extension.

We record two identities for later use. Differentiating \eqref{eq:angular}
and \eqref{eq:phi} at \(z=re^{i\theta}\) with \(f(z)\ne0\) gives
\begin{equation}\label{eq:angularsecond}
\begin{aligned}
 \partial_{\theta\theta}\log|f(re^{i\theta})|^2
 &=-2\Re\bigl(zh_f'(z)\bigr)\\
 &=\sin^2\theta\,\Phi_r''(\cos\theta)-\cos\theta\,\Phi_r'(\cos\theta).
\end{aligned}
\end{equation}
At either finite endpoint, Taylor expansion gives
\begin{equation}\label{eq:taylorep}
 \Phi_r(\xi\cos\theta)=\Phi_r(\xi)
 -\xi\Phi_r'(\xi)\left(\frac{\theta^2}{2}-\frac{\theta^4}{24}\right)
 +\frac{\Phi_r''(\xi)}{8}\theta^4+O(\theta^6).
\end{equation}

For \(a\in\R\), the expression
\[
|re^{i\theta}-a|^2=r^2+a^2-2rac
\]
is affine in \(c\), so its logarithm is concave wherever finite.
For functions in \(\LP\), we shall obtain strict concavity of \(\Phi_r\)
unless \(f(z)=Cz^\nu e^{\alpha z}\). To describe \(\M(f)\) near
a real junction point, we shall need the inequality \(\Phi_r''<0\)
also at the corresponding endpoint.

\begin{theorem}\label{thm:concavity}
Suppose that \(f\) is real entire, has no non-real zeros, and satisfies \(\Phi_r''(c)<0\) for every \(r>0\) and every \(c\in[-1,1]\) where \(\Phi_r(c)\) is finite. Then \(\M(f)\) is connected, and each circle of positive radius centred at the origin meets \(\M(f)\) in either one real point or two conjugate non-real points.

A non-zero point is a junction point of \(f\) if and only if it is a real number \(x\) such that \(h_f'(x)=0\). Every such zero of \(h_f'\) is simple or double.
\begin{enumerate}
\item At a simple zero, there are three maximum half-arcs. Two have opposite tangent directions perpendicular to the real axis, and the third is a real half-arc.
\item At a double zero, two maximum arcs cross at an angle of \(\pi/3\), giving four maximum half-arcs.
\end{enumerate}
\end{theorem}

The two configurations are illustrated in Figure~\ref{fig:cubics}. In part (1), the three tangent directions divide a full turn into two right angles and a straight angle. In part (2), the four sectors between consecutive tangent directions alternate between \(\pi/3\) and \(2\pi/3\).

\Needspace{13\baselineskip}
The next lemma describes \(\M(f)\) near a real point \(a\) which is the
unique maximum point on its circle. We state it for real entire functions
since in Section~\ref{sec:dynamics} we apply it to iterates of \(f\), which
need not belong to \(\LP\).

\begin{lemma}\label{lem:local}
Suppose that \(f\) is real entire and that \(a\in\R\setminus\{0\}\) satisfies
\[
\M(f)\cap\{|z|=|a|\}=\{a\},\qquad h_f'(a)=0.
\]
For \((t,\theta)\) near \((0,0)\), set
\[
U(t,\theta)=\log|f(ae^{t+i\theta})|^2=\Phi_{|a|e^t}(\sgn(a)\cos\theta).
\]
Put \(A:=U_{t\theta\theta}(0,0)\) and suppose that
\(B:=U_{\theta\theta\theta\theta}(0,0)<0\). Then \(a\) is a junction
point of \(f\). In the coordinates \(z=ae^{t+i\theta}\), the following
description of \(\M(f)\) holds near \(a\).
\begin{enumerate}
\item If \(A\ne0\), the three maximum half-arcs are the real half-arc
\(\theta=0,\ At\le0\) and the two halves of the analytic arc
\[
 t=T(\theta^2)=-\frac{B}{6A}\theta^2+O(\theta^4).
\]
The non-real pair occurs precisely for \(At>0\).
\item If \(A=0\), then \(h_f'''(a)\ne0\) and the maximum arcs are
\(\theta=\pm t\sqrt{\sigma(t)}\), where \(\sigma\) is real analytic
and \(\sigma(0)=3\). They cross at an angle of \(\pi/3\).
\end{enumerate}
\end{lemma}

\begin{proof}
Put \(h=h_f\). Since \(f(a)\ne0\), we may choose the local logarithm
\[
\Psi(w)=\log\frac{f(ae^w)}{f(a)},\qquad \Psi(0)=0.
\]
Its Taylor coefficients are real, and
\[
U(t,\theta)=\log|f(a)|^2+2\Re\Psi(t+i\theta).
\]
Thus \(U\) is harmonic and even in \(\theta\). Using \(\Psi'(w)=h(ae^w)\) and \(h'(a)=0\), we calculate
\begin{equation}\label{eq:AB}
\begin{aligned}
U_{\theta\theta}(0,0)&=-2ah'(a)=0,\\
A=U_{t\theta\theta}(0,0)&=-2a^2h''(a),\\
B&=6a^2h''(a)+2a^3h'''(a).
\end{aligned}
\end{equation}
Since \(U_\theta\) is odd in \(\theta\), its Taylor series gives
\[
U_\theta(t,\theta)=\theta Q(t,\theta^2),
\]
where \(Q(t,s)\) is real analytic near \((0,0)\). Comparing coefficients gives
\[
Q(0,0)=0,\qquad Q_t(0,0)=A,\qquad Q_s(0,0)=B/6<0.
\]
By the real-analytic implicit function theorem, the zeros of \(Q\)
near \((0,0)\) form a graph \(s=\eta(t)\), with \(\eta(0)=0\).
Choose \(\theta_0>0\) small enough that, for all sufficiently small
\(|t|\) and \(|\theta|<\theta_0\), we have \(Q_s(t,\theta^2)<0\)
and the stationary points are given by \(\theta=0\) and, if
\(\eta(t)>0\), by \(\theta=\pm\sqrt{\eta(t)}\).

All maximum points on \(|z|=|a|e^t\) are among these. Indeed,
\[
\max_{\theta_0\le|\theta|\le\pi}|f(ae^{t+i\theta})|^2<|f(ae^t)|^2
\]
holds at \(t=0\) by uniqueness of the maximum at \(a\), and persists
for small \(|t|\) by compactness and continuity.

Suppose first that \(A\ne0\). Then
\[
\eta(t)=-\frac{6A}{B}t+O(t^2),\qquad U_{\theta\theta}(t,0)=At+O(t^2).
\]
For small \(t\) with \(At<0\), we have \(\eta(t)<0\), so \(\theta=0\)
gives the unique global maximum. If \(At>0\), then \(\theta=0\) gives
a strict local minimum. At \(\theta=\pm\sqrt{\eta(t)}\) we have
\[
U_{\theta\theta}(t,\theta)=2\theta^2Q_s(t,\theta^2)<0.
\]
Both points give global maxima, since they are conjugate and at least
one of them must attain the maximum.

As \(\eta'(0)\ne0\), the analytic inverse \(T\) of \(\eta\) satisfies
\(T'(0)=-B/(6A)\). For \(t=T(\theta^2)\) and small \(\theta\ne0\),
we have \(At=-B\theta^2/6+O(\theta^4)>0\) and \(\eta(t)=\theta^2\).
Thus the maximum points on these circles form, together with \(a\),
the regular analytic arc
\[
z(\theta)=a\exp\bigl(T(\theta^2)+i\theta\bigr),\qquad z'(0)=ia\ne0.
\]
Its two halves continue one another through \(a\) with a vertical tangent.
The third maximum half-arc lies on the real axis and has a distinct
analytic continuation.

Now suppose that \(A=0\). Harmonicity gives \(U_{tt\theta\theta}(0,0)=-B\), and hence
\[
Q(t,s)=-\frac{B}{2}t^2+\frac{B}{6}s+O(|t|^3+|t||s|+s^2).
\]
It follows that
\[
\eta(t)=3t^2+O(t^3)=t^2\sigma(t),\qquad \sigma(0)=3.
\]
For small \(t\ne0\), we have \(Q(t,0)>0\), so \(\theta=0\) gives a
strict local minimum. As before, the two non-real stationary points
give the global maxima. Together with \(a\) they form two maximum arcs,
given in logarithmic coordinates by
\[
\theta=\pm t\sqrt{\sigma(t)}.
\]
Each choice of sign gives one analytic arc through \(a\), joining
an upper half-arc to a lower one. The tangent lines
\(\theta=\pm\sqrt3\,t\) meet at an angle of \(\pi/3\), which the
conformal map \(t+i\theta\mapsto ae^{t+i\theta}\) preserves.
Also, \eqref{eq:AB} gives \(2a^3h'''(a)=B\ne0\).
\end{proof}

\begin{proof}[Proof of Theorem~\ref{thm:concavity}]
For each \(r>0\), continuity of \(|f|^2\) on the circle gives a maximising cosine \(c(r)\in[-1,1]\). Since all zeros of \(f\) are real, \(\Phi_r\) is finite on
\((-1,1)\). An endpoint where \(f\) vanishes cannot maximise.
Strict concavity gives a unique \(c(r)\), hence either one real
maximum point or a conjugate pair.

To prove continuity in \(r\), write
\[
G(r,c)=\left|f\left(r\left(c+i\sqrt{1-c^2}\right)\right)\right|^2,
\]
which is continuous for \(r>0\) and \(-1\le c\le1\). Suppose that \(r_n\to r>0\), and take any subsequence for which \(c(r_{n_k})\to c_*\). For every \(c\in[-1,1]\),
\[
G(r_{n_k},c(r_{n_k}))\ge G(r_{n_k},c).
\]
Passing to the limit shows that \(c_*\) maximises \(G(r,\cdot)\), so \(c_*=c(r)\) by uniqueness. Compactness of \([-1,1]\) now gives \(c(r_n)\to c(r)\). Thus the two paths
\[
z_\pm(r)=r\bigl(c(r)\pm i\sqrt{1-c(r)^2}\bigr),\qquad r>0,
\]
are continuous. Since \(|z_\pm(r)|=r\), they extend continuously to \(z_\pm(0)=0\). Their images cover \(\M(f)\) and meet at the origin, proving connectedness.

Evaluating \eqref{eq:angularsecond} at \(\theta=0\) and \(\theta=\pi\) yields
\begin{equation}\label{eq:endpoints}
\Phi_r'(1)=2rh_f'(r),\qquad \Phi_r'(-1)=2rh_f'(-r),
\end{equation}
whenever the relevant endpoint value is finite. Let \(x\in\R\setminus\{0\}\) satisfy \(h_f'(x)=0\). By \eqref{eq:endpoints}, \(\Phi_{|x|}'(\sgn x)=0\).
Strict concavity makes \(\sgn x\) the unique maximising cosine, so
\(x\) is the unique maximum point on its circle.

Define
\[
U_x(t,\theta)=\log|f(xe^{t+i\theta})|^2=\Phi_{|x|e^t}(\sgn(x)\cos\theta).
\]
Since the first derivative of \(\Phi_{|x|}\) vanishes at the corresponding endpoint, \eqref{eq:taylorep} gives
\[
(U_x)_{\theta\theta\theta\theta}(0,0)=3\Phi_{|x|}''(\sgn x)<0.
\]
By Lemma~\ref{lem:local}, \(x\) is a junction point of \(f\) with the
stated configuration, and the zero of \(h_f'\) is simple or double.

At a non-real maximum point \(z_0=r_0e^{i\theta_0}\), the cosine \(c_0=\cos\theta_0\) is an interior maximiser, so \(\Phi_{r_0}'(c_0)=0\) and
\[
\left.\partial_{\theta\theta}\log|f(r_0e^{i\theta})|^2\right|_{\theta=\theta_0}=\sin^2\theta_0\,\Phi_{r_0}''(c_0)<0.
\]
By \eqref{eq:angularsecond}, this implies \(h_f'(z_0)\ne0\), so Proposition~\ref{prop:level}(3) rules out a junction point at \(z_0\).
At a real junction point \(x\), the same proposition gives \(h_f'(x)=0\).
\end{proof}

\begin{remark}\label{rem:counts}
Suppose that \(f\) satisfies the hypotheses of Theorem~\ref{thm:concavity}
and \(x\ne0\) is a real zero of \(h_f'\). If \(x\) is a simple zero,
the number of maximum points changes between one and two as the radius
passes through \(|x|\). By \eqref{eq:AB}, the non-real pair occurs on
nearby circles of larger radius if \(h_f''(x)<0\), and of smaller radius
if \(h_f''(x)>0\). If \(x\) is a double zero, nearby circles on both
sides have two maximum points, while the circle of radius \(|x|\)
itself has one.
\end{remark}

\subsection{The Laguerre--Pólya class}
We now show that every non-monomial function in \(\LP\) satisfies the strict-concavity hypothesis of Theorem~\ref{thm:concavity}, except for the functions \(Cz^\nu e^{\alpha z}\), whose maximum modulus sets can be described directly. A real entire function belongs to \(\LP\) if and only if it has the representation
\begin{equation}\label{eq:product}
f(z)=Cz^\nu e^{-bz^2+\alpha z}\prod_j\left(1-\frac{z}{a_j}\right)e^{z/a_j},
\end{equation}
where \(C\in\R\setminus\{0\}\), \(\nu\ge0\) is an integer, \(b\ge0\), \(\alpha\in\R\), the \(a_j\) are non-zero real numbers, and \(\sum_j a_j^{-2}<\infty\). The product may be finite or empty, and zeros are listed with multiplicity. For the equivalence with the approximation definition in the introduction, see \cite[Chapter~VIII, \S1, Theorem~3]{Lev80}.

\begin{proof}[Proof of Theorem~\ref{thm:LP}]
For a function with representation \eqref{eq:product}, the monomial factor is constant in modulus on each circle. The Gaussian factor contributes \(-4br^2c^2+2br^2\) to \(\Phi_r\), and the linear exponential contributes \(2\alpha rc\). Where \(\Phi_r\) is finite, the contribution of the complete canonical factor \((1-z/a_j)e^{z/a_j}\) is the real-valued function
\[
L_j(r,c)=\log\left(1+\frac{r^2}{a_j^2}-\frac{2rc}{a_j}\right)+\frac{2rc}{a_j}.
\]
For an infinite product, the terms of order \(a_j^{-1}\) cancel
in \(L_j\) and its first derivative. On compact sets of \((r,c)\)
where \(\Phi_r(c)\) is finite, we therefore have
\[
L_j(r,c)=O(a_j^{-2}),\qquad \partial_cL_j(r,c)=O(a_j^{-2}),\qquad \partial_{cc}L_j(r,c)=O(a_j^{-2}),
\]
uniformly as \(j\to\infty\). The estimates also hold in sufficiently small neighbourhoods across endpoints where \(f(\pm r)\ne0\). Since \(\sum_j a_j^{-2}<\infty\), the series and its first two \(c\)-derivatives converge uniformly on these sets. Hence we may differentiate twice term by term, giving, wherever \(\Phi_r\) is finite,
\begin{equation}\label{eq:phidd}
\Phi_r''(c)=-8br^2-4r^2\sum_j\frac{a_j^2}{(r^2+a_j^2-2ra_jc)^2}.
\end{equation}

If \(b>0\) or the product is non-empty, \eqref{eq:phidd} is strictly negative, so Theorem~\ref{thm:concavity} proves all the assertions. Otherwise \(f(z)=Cz^\nu e^{\alpha z}\), with \(\alpha\ne0\) since monomials are excluded. Its unique maximum on each circle of positive radius lies on the real ray of sign \(\alpha\), and \(h_f'=\alpha\) has no zeros. This proves the remaining case.
\end{proof}

\begin{example}[A zero-free function with one junction point]\label{ex:gauss}
Let
\[
f(z)=e^{-bz^2+\alpha z},\qquad b>0,\quad\alpha\in\R\setminus\{0\},\qquad x=\frac{\alpha}{4b}.
\]
Then \(h_f(z)=-2bz^2+\alpha z\) and \(h_f'(z)=-4bz+\alpha\). By Theorem~\ref{thm:LP}, \(x\) is the only junction point of \(f\). The three maximum half-arcs at \(x\) can be seen from the formula
\[
\M(f)=\{tx:0\le t\le1\}\cup\{x+iy:y\in\R\}.
\]
Indeed, the logarithm of the squared modulus on \(|z|=r\) is
\[
-4br^2c^2+2br^2+2\alpha rc.
\]
Its maximising cosine is \(\alpha/(4br)\) when this belongs to \([-1,1]\), and otherwise the nearer endpoint. If we allow \(\alpha=0\), then \(\M(f)\) is the imaginary axis and \(f\) has no junction points.
For related work on the maximum curves of exponentials of quadratics,
see \cite[Example~1.2]{HTW13} and \cite{KK17}.
\end{example}

\begin{example}[A junction point with four half-arcs]\label{ex:Q}
Consider the cubic with only real zeros
\[
Q(z):=1-9z-9z^2+z^3=(z+1)(z^2-10z+1).
\]
Its zeros are \(-1\) and \(5\pm2\sqrt6\), and
\begin{equation}\label{eq:hq}
h_Q'(z)=\frac{-9(z-1)^2(z^2+6z+1)}{Q(z)^2}.
\end{equation}
Theorem~\ref{thm:LP} shows that its junction points are \(-3\pm2\sqrt2\) and \(1\). There are three maximum half-arcs at each of the first two points.
At \(1\), two maximum arcs cross at an angle of \(\pi/3\).
The maximum modulus set in Figure~\ref{fig:cubics}(b) can be obtained from the maximising cosine
\[
c_Q(r)=\max\left\{-1,\frac{3(1+r^2)-2\sqrt{3-2r^2+3r^4}}{2r}\right\}.
\]
Indeed, differentiation of \(|Q(re^{i\theta})|^2\) with respect to \(c=\cos\theta\) gives
\[
6r\bigl(4r^2c^2-12r(1+r^2)c-3+26r^2-3r^4\bigr).
\]
The larger critical cosine exceeds \(1\). The smaller one is at most \(1\),
with equality only at \(r=1\), since
\[
 4(3r^4-2r^2+3)-(3r^2-2r+3)^2=3(r-1)^2(r^2+6r+1).
\]
The smaller one gives the maximum whenever it belongs to \([-1,1]\),
and otherwise the maximum is at \(c=-1\). Finally,
\(z^3Q(1/z)=Q(z)\), so \(\M(Q)\setminus\{0\}\) is invariant under
\(z\mapsto1/\overline z\). This interchanges the two negative junction
points and fixes the crossing at \(1\).
\end{example}

%% file: sec4.tex
\section{Polynomials with prescribed numbers of junction points}\label{sec:polynomials}

We first use Theorem~\ref{thm:LP} to attain the bound in
Theorem~\ref{thm:poly}(i). We then consider the polynomials \(p_n\)
and determine the minimum degree \(D(n)\).

\subsection{Sharpness of the upper bound}

We choose real zeros of alternating sign whose successive moduli have
ratio at least \(100\). Any sufficiently large lower bound would do,
and \(100\) keeps the estimates simple.

\begin{proposition}\label{prop:sharp}
Suppose that \(d\geq 2\) and that \(A_0,\ldots,A_{d-1}\) are positive real numbers with
\(A_{j+1}\geq 100 A_j\) for \(0\le j\le d-2\). Put \(a_j=(-1)^j A_j\)
for \(0\le j\le d-1\) and set
\[
  q(z):=\prod_{j=0}^{d-1}(1-z/a_j).
\]
Then \(h'_q\) has exactly one zero in each of the intervals
\begin{equation}\label{eq:gaps}
  (2A_j,A_{j+1}/2),\quad (-A_{j+1}/2,-2A_j),\qquad 0\leq j\leq d-2.
\end{equation}
These zeros are simple, there are no others, and they are the
\(2d-2\) junction points of \(q\).
\end{proposition}

\begin{proof}
The formula for \(h'_p\) in the proof of Proposition~\ref{prop:bound} gives
\[
  h'_q(z)=-\sum_{j=0}^{d-1}\frac{a_j}{(z-a_j)^2}.
\]
We first show that, for \(0\le j\le d-1\),
\begin{equation}\label{eq:sign}
  \sgn h'_q(x)=-\sgn a_j\quad\text{for real \(x\) with } |x|=A_j/2\text{ or }|x|=2A_j.
\end{equation}
At any of these four points, the \(j\)th summand has modulus at least \(1/(9A_j)\). For \(i<j\), we have \(|x-a_i|\geq 0.49A_j\) and \(\sum_{i<j}A_i\leq A_j/99\). For \(i>j\), we have \(|x-a_i|\geq 0.98A_i\) and \(\sum_{i>j}A_i^{-1}\leq 1/(99A_j)\). Hence
\[
  \sum_{i\ne j}\left|\frac{a_i}{(x-a_i)^2}\right|
  \leq \frac{1}{99A_j}\left(\frac{1}{0.49^2}+\frac{1}{0.98^2}\right)
  <\frac{1}{9A_j},
\]
so the \(j\)th summand determines the sign of \(h'_q(x)\), giving \eqref{eq:sign}.

Consecutive \(a_j\) have opposite signs. Thus \(h'_q\) has opposite signs at the endpoints of each interval in \eqref{eq:gaps}, and none of these intervals contains a pole. The intermediate value theorem gives \(2d-2\) distinct real zeros. The numerator of \(h'_q\) has degree at most \(2d-2\), so these zeros are simple and there are no others. By Theorem~\ref{thm:LP}, they are the junction points of \(q\). The estimates leading to \eqref{eq:sign} also hold for infinite sequences satisfying the same separation condition. We will use them in Section~\ref{sec:infinite}.
\end{proof}

\subsection{An explicit polynomial for each positive count}

We start with the cubic shown in Figure~\ref{fig:cubics}(a). This
example outside \(\LP\) also shows that a branch point of \(L(f)\)
need not be a maximum point.
For the rotated cubic \(P(iz)=1+z^2+iz^3\) near zero, see \cite[Figure~1]{EPS21}.

\begin{proposition}\label{prop:cubic}
Let \(P(z)=1-z^2-z^3\), and let \(\lambda\) be the unique positive root of
\(\lambda^3-9\lambda-4=0\). Then \(\lambda\) is the only junction point of \(P\).
For \(0<r<\lambda\), the maximum points on \(|z|=r\) form a non-real
conjugate pair. For \(r\geq\lambda\), the only maximum point is \(r\).
\end{proposition}

\begin{proof}
Fix \(r>0\) and put \(G_r(c)=|P(re^{i\theta})|^2\), where \(c=\cos\theta\). Expansion gives
\[
  G_r(c)=1+2r^2+r^4+r^6-4r^2c^2-8r^3c^3+(6r^3+2r^5)c,
\]
and hence
\[
  G'_r(c)=-2r^2(12rc^2+4c-3r-r^3).
\]
The two roots of \(G'_r(c)=0\) are
\[
  c_\pm(r)=\frac{-1\pm\sqrt{1+9r^2+3r^4}}{6r},\qquad c_-(r)<0<c_+(r).
\]
Since \(G'_r\) is positive between these roots and negative outside,
the maximum on \([-1,0]\) occurs at an endpoint. Now
\[
  G_r(0)-G_r(-1)=2r^2(2-r+r^3)>0,
\]
because \(r^3-r\geq -2/(3\sqrt 3)\) for \(r\geq 0\). Since \(G'_r(0)>0\),
the global maximum is attained in \((0,1]\), where
\(G''_r(c)=-8r^2-48r^3c<0\). Thus the maximising cosine is unique and
is given by
\[
  c_*(r)=\min\{1,c_+(r)\}.
\]
To determine when \(c_*(r)=1\), observe that
\(G'_r(1)=2r^2(r^3-9r-4)\). The cubic has a root in each
of \((-3,-2)\), \((-1,0)\) and \((3,4)\), by the signs at the endpoints.
Thus \(c_+(r)<1\) for \(r<\lambda\), \(c_+(\lambda)=1\) and
\(c_+(r)>1\) for \(r>\lambda\). This gives the stated maximum points.

We now examine how these branches meet at \(\lambda\). Implicit differentiation gives
\[
  c'_+(\lambda)=\frac{3\lambda^2-9}{24\lambda+4}>0.
\]
Thus, near \((r,\theta)=(\lambda,0)\), the equation \(\cos\theta=c_+(r)\) has an analytic solution
\[
  r(\theta)=\lambda-\frac{\theta^2}{2c'_+(\lambda)}+O(\theta^4).
\]
The parametrisation \(z(\theta)=r(\theta)e^{i\theta}\) is regular, since \(z'(0)=i\lambda\ne 0\). The upper and lower maximum half-arcs continue one another through
\(\lambda\) with a vertical tangent. The third lies on the real ray
\([\lambda,\infty)\), so \(\lambda\) is a junction point of \(P\).

To exclude other junction points, observe that
\[
  h'_P(z)=\frac{z(z^3-9z-4)}{P(z)^2}.
\]
Apart from \(0\) and \(\lambda\), the only zeros of \(h'_P\) are the
two negative roots found above. They are branch points of \(L(P)\) by
Proposition~\ref{prop:level}(2), but neither belongs to \(\M(P)\),
since \(c_*(r)>0\) for all \(r>0\). Proposition~\ref{prop:level}(3)
therefore gives the uniqueness of \(\lambda\).
\end{proof}

\begin{corollary}\label{cor:pn}
For every \(n\geq 1\), the polynomial \(p_n(z)=1-z^{2n}-z^{3n}\) has exactly \(n\) junction points, namely
\[
  \lambda^{1/n}e^{2\pi i j/n},\qquad 0\leq j\leq n-1.
\]
\end{corollary}

\begin{proof}
Apply Proposition~\ref{prop:composition} to \(p_n(z)=P(z^n)\) and use Proposition~\ref{prop:cubic}.
\end{proof}

\subsection{Minimum degree}

Propositions~\ref{prop:bound} and~\ref{prop:sharp} give the minimum degree
for every positive even number of junction points. For odd numbers,
we first show why one junction point is exceptional.

\begin{lemma}\label{lem:quadratic}
A non-monomial quadratic polynomial with a junction point has exactly two.
\end{lemma}

\begin{proof}
Suppose that \(a\) is a junction point of a quadratic \(p\). Since \(a\in\M(p)\), we have \(p(a)\ne 0\), and we may replace \(p\) by \(q(z)=p(az)/p(a)\). Proposition~\ref{prop:composition} shows that this preserves the number of junction points and gives a junction point at \(1\), with \(q(1)=1\). By Proposition~\ref{prop:level},
\[
  u:=h_q(1)\in\R,\qquad h'_q(1)=0.
\]
Using \(q(1)=1\) in these identities yields
\[
  q'(1)=u,\qquad q''(1)=u^2-u.
\]
These values determine the coefficients of the quadratic. We obtain
\[
  q(z)=A+Bz+Cz^2,\qquad
  A=\frac{(u-1)(u-2)}{2},\qquad B=u(2-u),\qquad C=\frac{u(u-1)}{2}.
\]
In particular, all coefficients of \(q\) are real.

On the unit circle, the squared modulus of \(q\) is a quadratic polynomial \(G(c)\) in \(c=\cos\theta\). Direct calculation gives \(G'(1)=0\) and \(G''=8AC\). Since \(1\) is a maximum point,
\[
  G(c)-G(1)=4AC(c-1)^2\leq 0\quad (-1\leq c\leq 1).
\]
Thus \(AC\leq 0\). Equality corresponds to \(u=0,1,2\), giving
\(q=1\), \(q=z\) or \(q=z^2\), respectively. All are excluded by
the hypotheses. Hence \(AC<0\), so \(0<u<2\), \(u\ne1\) and the two
zeros of \(q\) are real and of opposite signs.

The formula for \(h'_q\) in the proof of Proposition~\ref{prop:bound} now gives
\[
  q(z)^2h'_q(z)=-\frac{u(u-1)(u-2)}{2}(z-1)(uz-u+2).
\]
Thus the zeros of \(h'_q\) are \(1\) and \((u-2)/u<0\), both simple.
By Theorem~\ref{thm:LP}, these are the two junction points of \(q\).
\end{proof}

For the remaining odd numbers we construct polynomials with one
double zero of \(h'_p\), keeping this zero fixed as the degree increases.
Write
\[
  N_p(z):=p(z)^2h'_p(z)=p(z)\bigl(p'(z)+zp''(z)\bigr)-zp'(z)^2.
\]
If \(p\) has degree \(d\) with leading terms \(a_dz^d+a_{d-1}z^{d-1}\),
then \(\deg N_p\le2d-2\) and the coefficient of \(z^{2d-2}\) is
\(a_da_{d-1}\). If \(r\ne0\) is a simple zero of \(p\), then
\(N_p(r)=-rp'(r)^2\ne0\). Thus when all zeros of \(p\) are simple
and non-zero, \(N_p\) and \(h'_p\) have the same zeros with the same
multiplicities.

\begin{proposition}\label{prop:odd}
For every \(d\ge3\) there is a real polynomial \(p\) of degree \(d\)
with distinct non-zero real zeros such that the zeros of \(h'_p\)
consist of a double zero at \(1\) and \(2d-4\) simple non-zero real
zeros. Consequently
\(p\) has exactly \(2d-3\) junction points.
\end{proposition}

\begin{proof}
For \(d=3\), take \(Q\) from Example~\ref{ex:Q}. By \eqref{eq:hq},
\(h'_Q\) has a double zero at \(1\) and two simple negative zeros.

Suppose that \(p\) has the required properties in degree \(d\), and
take \(p\) monic. Counting multiplicities, \(N_p\) has \(2d-2\) zeros,
so its coefficient \(c\) of \(z^{2d-2}\) is non-zero. Fix \(B>1\) so
large that all these zeros lie in \((-B,B)\) and \(cN_p(\pm B)>0\).
For small real \(\varepsilon\) with \(\varepsilon c<0\), put
\[
  q(z)=p(z)+\varepsilon(z-1)^{d+1}.
\]
Since \(d\ge3\), the values and first three derivatives of \(q\) and
\(p\) at \(1\) agree. Hence \(N_q(1)=N_q'(1)=0\) and \(q(1)=p(1)\ne0\).

Choose small disjoint real intervals about the zeros of \(p\), avoiding
zero, on each of which \(p'\) has constant non-zero sign. For small
\(|\varepsilon|\), \(q'\) has the same sign as \(p'\) there and \(q\)
has opposite signs at the endpoints. Thus \(q\) has a simple real zero
in each interval. Its remaining zero is real by
conjugation and tends to infinity in modulus, since the sum of the
zeros is \(d+1-1/\varepsilon\). Similarly, the \(2d-4\) simple zeros
of \(N_p\) persist as simple non-zero real zeros of \(N_q\) in
\((-B,B)\), away from \(1\), and \(cN_q(\pm B)>0\).

The coefficient of \(z^{2d}\) in \(N_q\) is
\(\varepsilon(1-(d+1)\varepsilon)\), of sign opposite to \(c\).
Thus \(N_q\) has a zero in each of \((-\infty,-B)\) and \((B,\infty)\).
This accounts for all \(2d\) zeros with multiplicity, so both new
zeros are simple and \(1\) is exactly double. Making \(q\) monic
leaves \(h_q\) unchanged, completing the induction. Theorem~\ref{thm:LP}
gives the claimed number of junction points.
\end{proof}

For instance, the quartic \(q(z)=100Q(z)+(z-1)^4\) has five junction
points. Direct substitution gives the signs
\[
  \begin{array}{c|rrrrrr}
    x & -\infty & -10 & -1 & 0 & 2 & +\infty\\ \hline
    q(x)   & + & - & + & + & - & +\\
    N_q(x) & + & - & + & - & - & +
  \end{array}
\]
so \(q\) has four distinct non-zero real zeros. The four sign changes
of \(N_q\) occur outside \((0,2)\). Together with its zero of order
at least two at \(1\), as in the proof above, they exhaust its degree
six. The claim follows from Theorem~\ref{thm:LP}.

\begin{proof}[Proof of Theorem~\ref{thm:poly}]
\textup{(i)} The upper bound follows from Proposition~\ref{prop:bound}, and Proposition~\ref{prop:sharp} proves its sharpness in every degree \(d\ge2\) by constructing \(2d-2\) junction points.

\textup{(ii)} The upper bound in Theorem~\ref{thm:poly}(i) gives
\[
  D(n)\geq\left\lceil\frac{n}{2}\right\rceil+1.
\]
For \(n=2m\), take \(d=m+1\) and \(A_j=100^j\) in Proposition~\ref{prop:sharp}. The resulting polynomial has \(2d-2=n\) junction points and attains equality. If \(n=2m+1\geq 3\), set \(d=m+2\). Then \(n=2d-3\), and Proposition~\ref{prop:odd} attains equality. Both constructions have distinct non-zero real zeros.

Finally, Proposition~\ref{prop:bound} and Lemma~\ref{lem:quadratic}
give \(D(1)\ge3\). To attain the minimum with distinct non-zero real
zeros, take
\[
  p(z)=(z-1)(z-2)(z+3)=z^3-7z+6.
\]
Then \(N_p=-2g\), where \(g(z)=14z^3-27z^2+21\). The two stationary
values of \(g\) are \(g(0)=21\) and \(g(9/7)=300/49\). Hence \(g\)
has just one real zero, which is negative. By Theorem~\ref{thm:LP},
\(p\) has exactly one junction point, so \(D(1)=3\).
\end{proof}

%% file: sec5.tex
\Needspace{16\baselineskip}
\section{Infinite products with real zeros}
\label{sec:infinite}

\subsection{Infinitely many junction points}
We apply the sign estimate from the proof of Proposition~\ref{prop:sharp}
to an infinite product.

\begin{theorem}\label{thm:infinite}
Suppose that $(A_j)_{j\geq 0}$ is a sequence of positive real numbers with
$A_{j+1}\geq 100 A_j$, and set $a_j:=(-1)^j A_j$. Then
\[
  f(z)=\prod_{j=0}^\infty (1-z/a_j)
\]
belongs to $\LP$ and is transcendental of order zero. Each of the intervals
\[
  (2A_j,A_{j+1}/2),\qquad (-A_{j+1}/2,-2A_j),\qquad j\geq 0,
\]
contains exactly one zero of $h_f'$. These zeros are simple and there
are no others in $\C$. They are precisely the junction points of $f$,
each with three maximum half-arcs.
\end{theorem}

\begin{proof}
Since $A_j\geq A_0 100^j$, the series $\sum_j A_j^{-1}$ converges. The
product converges locally uniformly to an entire function $f$ with
$f(0)=1$ and zeros $a_j$. The partial products have only real zeros,
so $f\in\LP$, and the infinitely many zeros of $f$ make it transcendental.

Logarithmic differentiation away from the zeros gives
\[
  h_f'(z)=-\sum_{j=0}^\infty \frac{a_j}{(z-a_j)^2},\qquad
  h_f''(z)=2\sum_{j=0}^\infty \frac{a_j}{(z-a_j)^3}.
\]
The series for $h_f'$ converges locally uniformly away from the poles,
since on each compact set avoiding them the summands are bounded by
$4/A_j$ for all sufficiently large $j$. This also justifies the second
differentiation.

The estimates leading to \eqref{eq:sign} also apply to this infinite
sequence, giving
\[
  \sgn h_f'(x)=-\sgn a_j\qquad
  \text{for real \(x\) with } |x|=A_j/2 \text{ or } |x|=2A_j.
\]
Thus $h_f'$ changes sign across each of the stated intervals, none of
which contains a pole. This gives a zero in each interval and excludes
the endpoints.

For the partial products $q_d$ of the first $d$ factors we have
$h'_{q_d}\to h_f'$ locally uniformly away from the poles. The closures
of the stated intervals form a locally finite family. A zero outside their union
would therefore have a small disc about it disjoint from all the
intervals and poles. By Rouché's theorem this disc would contain a
zero of $h'_{q_d}$ for large $d$, contrary to Proposition~\ref{prop:sharp}.
Likewise, two zeros in one interval, counted with multiplicity, would
persist in one or two small discs meeting the real axis only in that
interval, again contradicting Proposition~\ref{prop:sharp}. The
assertions about junction points follow from Theorem~\ref{thm:LP}.

Finally,
\[
  \log M(r,f)\leq \sum_{j=0}^\infty \log(1+r/A_j)
  \leq \sum_{j=0}^\infty \log\bigl(1+r/(A_0 100^j)\bigr)
  =O\bigl((\log r)^2\bigr)
\]
as $r\to\infty$. To obtain the last estimate, split the sum at
$j=\lfloor\log_{100}(r/A_0)\rfloor$. There are $O(\log r)$ initial terms,
each of size $O(\log r)$, and the tail is bounded by a geometric series
using $\log(1+x)\leq x$. It follows that $\rho(f)\leq 0$. Since the order
of a non-constant entire function is non-negative, $\rho(f)=0$.
\end{proof}

Taking \(A_j=100^j\) in Theorem~\ref{thm:infinite} gives Example~\ref{ex:F}.

\subsection{An escaping orbit of junction points}\label{subsec:orbit}

To control the images of the junction points, we start with zeros of
alternating sign and moduli \(e^{2Tj}\), where \(T\) is large. In each
selected gap, \(v_n\) moves \(x_n\) near the geometric mean of the
two moduli, and \(t_n\) changes the modulus of the outer zero.

\begin{proposition}\label{prop:orbit}
For every sufficiently large \(T\) there are real sequences \((t_n)\)
and \((v_n)\), with \(|t_n|\le1\) and \(|v_n|\le1/4\), for which
\eqref{eq:degrees} and \eqref{eq:tuned} below define a transcendental
entire function \(f\in\LP\) of order zero and positive numbers
\(x_n\to\infty\) satisfying, for all \(n\ge0\),
\begin{equation}\label{eq:orbit}
  h_f'(x_n)=0,\qquad h_f''(x_n)<0,\qquad
  f(x_n)=M(x_n,f)=x_{n+1}.
\end{equation}
In particular, each \(x_n\) is a junction point of \(f\).
\end{proposition}

\begin{proof}
Before varying the parameters, consider the geometric mean
\(x=e^{(2d-1)T}\) of two successive moduli. The corresponding terms
in \(h_f'(x)\) nearly cancel because the zeros have opposite signs.
The first \(d\) factors of the product give a main term in
\(\log|f(x)|\) of
\[
  d\log x-2T\sum_{j=0}^{d-1}j=d^2T.
\]
For this to be the logarithm of the next selected geometric mean,
its index \(d'\) must satisfy \(2d'-1=d^2\). We therefore take
\begin{equation}\label{eq:degrees}
  d_0=9,\qquad d_{n+1}=\frac{d_n^2+1}{2},\qquad n\ge0.
\end{equation}
Since the square of an odd integer is \(1\) modulo \(8\), we have
\(d_n\equiv1\pmod4\). We take \(d_0=9\), the least positive integer
in this congruence class satisfying \(d_0^2+1>8d_0\). Thus
\(d_{n+1}>4d_n\) and \(d_{n+1}-d_n=(d_n-1)^2/2\ge32\).

With the signs of Theorem~\ref{thm:infinite}, the first \(d_n\)
zeros would include \((d_n+1)/2\) positive ones, an odd number.
The product would then be negative at \(x_n\). We reverse the signs
and put
\begin{equation}\label{eq:tuned}
  a_j=(-1)^{j+1}e^{2Tj+u_j},\qquad
  f(z)=\prod_{j=0}^\infty(1-z/a_j),\qquad
  x_n=e^{(2d_n-1)T+v_n},
\end{equation}
where \(u_{d_n}=t_n\) and \(u_j=0\) otherwise. Write
\(\varepsilon=e^{-T}\). All estimates as \(T\to\infty\) are uniform
in \(n\) and in the parameters throughout the stated intervals.
Since no two consecutive \(u_j\) are non-zero,
\begin{equation}\label{eq:ratios}
  e^{2T-1}\le |a_{j+1}/a_j|\le e^{2T+1}.
\end{equation}
Thus for \(T\ge\tfrac12+\log 10\), Theorem~\ref{thm:infinite}
applied to \(f(-z)\) gives the assertions about \(f\) and its order.

Fix \(n\) and write \(d=d_n\) and \(x=x_n\). Both \(x/|a_{d-1}|\)
and \(|a_d|/x\) are at least \(e^{T-5/4}>1\). Exactly \((d-1)/2\)
of the first \(d\) zeros are positive, so \(f(x)>0\) since this
number is even. Put
\[
  r_{i,n}=
  \begin{cases}
     a_i/x,& i<d,\\
     x/a_i,& i\ge d,
  \end{cases}
  \qquad\text{and write }r_i=r_{i,n}.
\]
Since \(d-1\equiv0\pmod4\), we have \(u_{d-1}=0\). Thus
\begin{equation}\label{eq:nearest}
 r_{d-1}=-\varepsilon e^{-v_n},\qquad
 r_d=\varepsilon e^{v_n-t_n},\qquad
 \sum_{i\ne d-1,d}|r_i|=O(\varepsilon^3).
\end{equation}
Indeed, for \(k\ge0\) each of \(|r_{d-1-k}|\) and \(|r_{d+k}|\),
when defined, is at most \(e^{5/4}\varepsilon^{2k+1}\). Hence
\[
  \sum_i |r_i|=O(\varepsilon),\qquad \sum_i r_i^2=O(\varepsilon^2).
\]

Substitution in the series for \(h_f'\) and \(h_f''\) in the proof
of Theorem~\ref{thm:infinite} gives
\begin{align*}
  xh_f'(x)&=-\sum_i\frac{r_i}{(1-r_i)^2}
       =\varepsilon(e^{-v_n}-e^{v_n-t_n})+O(\varepsilon^2),\\
  \frac{x^2h_f''(x)}2
       &=\sum_{i<d}\frac{r_i}{(1-r_i)^3}
          -\sum_{i\ge d}\frac{r_i^2}{(1-r_i)^3}
       =-\varepsilon e^{-v_n}+O(\varepsilon^2).
\end{align*}
Thus \(a_{d-1}<0\) gives the leading term in the second estimate,
ensuring \(h_f''(x)<0\) for all sufficiently large \(T\).
Taking out \(-x/a_i\) for \(i<d\) gives
\begin{align*}
  \log f(x)
   &=d\log x-\sum_{i<d}\log|a_i|+\sum_i\log(1-r_i)\\
   &=d^2T+dv_n-\sum_{\ell<n}t_\ell+O(\varepsilon).
\end{align*}
Hence, by \eqref{eq:degrees},
\[
  \log f(x_n)-\log x_{n+1}
  =d_nv_n-\sum_{\ell<n}t_\ell-v_{n+1}+O(\varepsilon).
\]

Fix any sufficiently large \(T\). The following signs hold simultaneously
for all \(n\), independently of the other parameters. On the faces
\(t_n=\pm1\), the sign of \(x_nh_f'(x_n)\) is that of \(t_n\), since
\[
  e^{-v_n}-e^{v_n-t_n}=e^{-v_n}(1-e^{2v_n-t_n}),\qquad |2v_n|\le\tfrac12.
\]
On the faces \(v_n=\pm1/4\), the sign of
\(\log f(x_n)-\log x_{n+1}\) is that of \(v_n\), since
\(d_n/4-n-1/4\ge2\), with equality at \(n=0\).

For \(N\ge1\), set \(t_n=v_n=0\) for \(n\ge N\), retaining the
infinite product in \eqref{eq:tuned}. Consider the \(2N\) functions
\[
  x_nh_f'(x_n),\qquad \log f(x_n)-\log x_{n+1},\qquad 0\le n<N.
\]
They depend continuously on the parameters. Indeed,
\(|a_i|^{-1}\le e^{1-2Ti}\) gives uniform convergence of the product
and its derivatives on compact sets for all parameter choices, and each
\(x_n\) stays strictly between \(|a_{d_n-1}|\) and \(|a_{d_n}|\).
The Poincaré--Miranda theorem therefore gives a common zero in the
remaining parameter box.

Pass to a diagonal subsequence along which every coordinate converges
as \(N\to\infty\). The same uniform convergence gives continuity under
this coordinatewise limit. For each fixed \(n\), the two equations
hold whenever \(N>n\), so \(h_f'(x_n)=0\) and \(f(x_n)=x_{n+1}\)
in the limit. The strict inequality \(h_f''(x_n)<0\) holds throughout
the closed parameter box by the uniform estimate above.
By Theorem~\ref{thm:LP}, \(x_n\) is a junction point of \(f\) and the unique
maximum point on its circle. Finally, \(x_n\to\infty\) by
\eqref{eq:tuned}.
\end{proof}

%% file: sec6.tex
\section{Junction points and fundamental loops}\label{sec:dynamics}

We first relate junction points of iterates to the order of contact
of certain level curves with circles. We then turn to the function of
Proposition~\ref{prop:orbit}. Since \(h_f''(x_n)<0\), Theorem~\ref{thm:LP}
gives the three half-arcs in Theorem~\ref{thm:web}(c).
In Sections~\ref{subsec:lifts} and~\ref{subsec:loops} we construct the
fundamental loops and prove (a), (b) and the assertions about the Fatou set.
We prove (d) in two steps, first establishing the intersections in
Section~\ref{subsec:intersections} and then ruling out regular \(C^2\)
subarcs in Section~\ref{subsec:maximal}.

\subsection{Junction points of iterates}

Suppose that \(f\) is transcendental entire, and let \(R\) and \(R_n\)
be as in the introduction. For \(r\ge R\) and \(m\ge0\), put
\[
  E_m(r):=\{z\in\C:|f^m(z)|\ge M^m(r,f)\}.
\]
Since \(M(\cdot,f)\) is strictly increasing, \(E_{m+1}(r)\subset E_m(r)\)
and the intersection of these closed sets is \(A_r(f)\). To study a
fundamental loop near a point of modulus \(R\), we first consider how
the boundaries of \(E_m(R)\) meet the circle of radius \(R\).

\begin{proposition}\label{prop:contact}
Suppose that \(f\in\LP\) is transcendental, \(m\ge1\), \(a\in E_m(R)\)
and \(|a|=R\).

\smallskip
\noindent\textup{(i)} The point \(a\) is a junction point of \(f^m\) if and only if
\(a,f(a),\ldots,f^{m-1}(a)\) are all junction points of \(f\).

\smallskip
\noindent\textup{(ii)} In the coordinates \(z=ae^{s+i\theta}\), the boundary of \(E_m(R)\)
near \(a\) is an analytic graph \(s=b(\theta)\). For some \(c>0\),
\[
  b(\theta)=
  \begin{cases}
     c\theta^4+O(\theta^6),&\text{if \(a\) is a junction point of \(f^m\)},\\
     c\theta^2+O(|\theta|^3),&\text{otherwise}.
  \end{cases}
\]
\end{proposition}

\begin{proof}
Put \(y_j=f^j(a)\). For \(0\le j\le m\) we have
\[
  R_m\le |y_m|\le M^{m-j}(|y_j|,f)\le M^{m-j}(R_j,f)=R_m.
\]
Thus \(|y_j|=R_j\) by strict monotonicity. In particular,
\(y_j\in\M(f)\) for \(j<m\), and \(|f^m(a)|=M(R,f^m)\). Choose
local logarithms
\[
  g_j(w)=\log\frac{f(y_je^w)}{y_{j+1}},\qquad g_j(0)=0,\qquad 0\le j<m,
\]
and put
\[
  p_j=g_j'(0)=h_f(y_j),\qquad q_j=\Re g_j''(0)=\Re(y_jh_f'(y_j)).
\]

Since \(\Re g_j(i\theta)\) has a maximum at \(\theta=0\),
\(p_j\) is real and \(q_j\ge0\). In fact \(p_j>0\).
To see this, put \(\mu(t)=\log M(e^t,f)\). For real \(s<0\) sufficiently close to zero,
\[
  \Re g_j(s)\le\mu(\log R_j+s)-\mu(\log R_j).
\]
Dividing by \(s\) and letting \(s\to0^-\) gives
\(p_j\ge\mu'_-(\log R_j)>0\), since \(\mu\) is strictly increasing and
convex by Hadamard's three-circles theorem.

At a non-real maximum point \(y_j\), the angular second derivative of
\(\log|f|^2\) is \(-2q_j<0\) by \eqref{eq:angularsecond} and
\eqref{eq:phidd}. At a real maximum point, \(q_j=0\) if and only if
\(h_f'(y_j)=0\). In the exceptional case \(f(z)=Cz^\nu e^{\alpha z}\)
we have \(q_j=|\alpha|R_j>0\). Hence, by Theorem~\ref{thm:LP},
\(q_j=0\) if and only if \(y_j\) is a junction point of \(f\).

Put \(G=g_{m-1}\circ\cdots\circ g_0\). Then
\[
  G(w)=\log\frac{f^m(ae^w)}{y_m},\qquad G'(0)=\prod_{j<m}p_j>0.
\]
Near \(a\), membership of \(E_m(R)\) is equivalent to
\(\Re G(s+i\theta)\ge0\). Since \(G'(0)>0\), the implicit function
theorem gives the boundary as an analytic graph \(s=b(\theta)\), with
\(b(0)=b'(0)=0\) and \(E_m(R)\) on the side \(s\ge b(\theta)\).
Differentiating twice and using the chain rule gives
\begin{equation}\label{eq:contact}
  b''(0)=\frac{\Re G''(0)}{G'(0)}
        =\sum_{j=0}^{m-1}\frac{q_j}{p_j}\prod_{k<j}p_k.
\end{equation}
All the summands are non-negative. If \(a\) is a junction point of
\(f^m\), Proposition~\ref{prop:level} gives
\(G''(0)=ah_{f^m}'(a)=0\), so every \(y_j\), \(j<m\), is a junction
point of \(f\).

Conversely, suppose that all these points are junction points. They
are real, so each \(g_j\) has real Taylor coefficients. By
\eqref{eq:taylorep} and \eqref{eq:endpoints},
\[
  g_j''(0)=0,\qquad
  g_j^{(4)}(0)=\tfrac32\Phi_{R_j}''(\sgn y_j)<0.
\]
For two such germs \(g,h\) fixing zero, the chain rule gives
\[
 \begin{aligned}
  (g\circ h)''(0)&=g'(0)h''(0)+g''(0)h'(0)^2=0,\\
  (g\circ h)^{(4)}(0)&=g'(0)h^{(4)}(0)+g^{(4)}(0)h'(0)^4<0,
 \end{aligned}
\]
since the first derivatives are positive.
Thus \(G''(0)=0\) and \(G^{(4)}(0)<0\). As \(a\) is the unique maximum
point of \(f\) on its circle, strict increase of \(M(r,f)\) shows that
the same is true of \(f^m\). Moreover,
\[
  h_{f^m}'(a)=G''(0)/a=0,\qquad
  \left.\frac{d^4}{d\theta^4}\log|f^m(ae^{i\theta})|^2\right|_{\theta=0}
  =2G^{(4)}(0)<0.
\]
Since \(f^m\) is real and transcendental, Lemma~\ref{lem:local} now
shows that \(a\) is a junction point of \(f^m\).

In this case \(b\) is even and expansion of \(\Re G(b(\theta)+i\theta)=0\)
gives
\[
  b(\theta)=-\frac{G^{(4)}(0)}{24G'(0)}\theta^4+O(\theta^6).
\]
In all other cases \eqref{eq:contact} gives \(b''(0)>0\).
\end{proof}

\begin{corollary}\label{cor:flat}
Suppose that \(f\in\LP\) is transcendental,
\(a\in A_R(f)\) and \(|a|=R\). If
\[
  \liminf_{\substack{z\to a\\z\in A_R(f)\setminus\{a\}}}
  \frac{|z|-R}{|z-a|^2}=0,
\]
then every point of the orbit of \(a\) is a junction point of \(f\).
\end{corollary}

\begin{proof}
If \(f^j(a)\) is not a junction point, Proposition~\ref{prop:contact}
with \(m=j+1\) gives \(b''(0)>0\). Since \(A_R(f)\subset E_m(R)\),
near \(a\) we have
\(s\ge b(\theta)\ge \kappa\theta^2\) on \(A_R(f)\) for some \(\kappa>0\). Hence
\(|z-a|^2=O(s^2+\theta^2)=O(|z|-R)\), a contradiction.
\end{proof}

As \(M(r,f)>r\) for \(r\ge R_n\) and \(L_n\subset A_{R_n}(f)\), the
corollary with \(R\) replaced by \(R_n\) gives the assertion in the
introduction for \(a\in L_n\) with \(|a|=R_n\).

For the function of Proposition~\ref{prop:orbit}, we may take \(R=x_0\)
as we shall see in Section~\ref{subsec:lifts}. Then
\(\partial E_m(R)\) has four-point contact with \(|z|=R\) at \(R\)
for every \(m\ge1\). On \(L_0\) the quotient in Corollary~\ref{cor:flat}
has liminf zero and infinite limsup at \(R\) (Section~\ref{subsec:intersections}).

\subsection{Pulling back circles}\label{subsec:lifts}

Take \(f\) and \(x_n\) as in Proposition~\ref{prop:orbit}, with \(T\)
sufficiently large for the estimates below. Since \(a_0=-1\) and all
the zeros are real,
\[
 M(r,f)\ge |f(ir)|=\prod_{j\ge0}(1+r^2/a_j^2)^{1/2}
 \ge (1+r^2)^{1/2}>r.
\]
We take \(R=x_0\), so that \(R_n=x_n\) by \eqref{eq:orbit}.

Near the circle of radius \(x_n\), the first \(d_n\) factors in
\eqref{eq:tuned} make \(f\) close to a constant multiple of \(z^{d_n}\).
We use logarithmic coordinates to pull the circle of radius \(x_N\)
back to a curve near the circle of radius \(x_n\), and then let
\(N\to\infty\).

On the strip \(S=\{w:|\Re w|\le1\}\) we have
\begin{equation}\label{eq:lift}
  f(x_ne^w)=x_{n+1}\exp P_n(w),\qquad
  P_n(w)=d_nw+\psi_n(w),\qquad P_n(0)=0.
\end{equation}
Indeed, with \(r_i=r_{i,n}\) as in \eqref{eq:nearest}, put
\[
  \psi_n(w)=\sum_{i\ge0}
  \bigl(\log(1-r_i e^{\sigma_i w})-\log(1-r_i)\bigr),\qquad
  \sigma_i=
  \begin{cases}
    -1,&i<d_n,\\
     1,&i\ge d_n.
  \end{cases}
\]
We use the power series for the logarithms. By \eqref{eq:nearest},
\(\sum_i|r_i|=O(\varepsilon)\), so the series for \(\psi_n\) and
its derivative converge uniformly on \(|\Re w|\le2\), giving a
holomorphic function on a neighbourhood of \(S\). In particular,
for some absolute constant \(C\),
\begin{equation}\label{eq:small}
  |\psi_n(w)|+|\psi_n'(w)|\le C\varepsilon=:\delta<1/10,
  \qquad w\in S,\quad n\ge0.
\end{equation}
Also, \(\psi_n\) is real symmetric and \(2\pi i\)-periodic.

To pull back a circle we invert the lift \(P_n\) on \(S\).
For \(v\in S\), the map \(w\mapsto(v-\psi_n(w))/d_n\) has Lipschitz
constant at most \(\delta/d_n\) on \(S\). Its image lies in the strip
\(|\Re w|\le(1+\delta)/d_n<1\). Its unique fixed point \(Q_n(v)\)
satisfies \(P_n(Q_n(v))=v\). Since \(|P_n'|\ge d_n-\delta\) on \(S\),
\(Q_n\) is holomorphic in the interior of \(S\). By \eqref{eq:small}
and uniqueness,
\begin{equation}\label{eq:inverse}
  |Q_n(v)-Q_n(u)|\le\frac{|v-u|}{d_n-\delta},\qquad
  Q_n(v+2\pi i d_n)=Q_n(v)+2\pi i.
\end{equation}

For \(n\le N\) put \(D_{n,N}=\prod_{j=n}^{N-1}d_j\), with \(D_{n,n}=1\).
We lift the pull-back of the circle of radius \(x_N\) to the strip,
scaling the parameter by \(D_{n,N}\) to obtain one full turn at level \(n\).
Put
\[
 W_{n,N}(t)=Q_n\circ\cdots\circ Q_{N-1}(iD_{n,N}t),\qquad
 W_{n,n}(t)=it,\qquad t\in\R.
\]

\begin{lemma}\label{lem:curves}
For each \(n\), the functions \(W_{n,N}\) and their first derivatives
converge uniformly on \(\R\) as \(N\to\infty\). The limit \(W_n\) satisfies
\begin{align}
  |W_n(t)-it|&\le 2\delta/d_n,&
  |W_n'(t)-i|&\le 3\delta/d_n,\label{eq:close}\\
  W_n(t+2\pi)&=W_n(t)+2\pi i,&
  P_n(W_n(t))&=W_{n+1}(d_nt).\label{eq:transport}
\end{align}
The estimates in \eqref{eq:close} hold also for \(W_{n,N}\), uniformly
in \(n,N\) and \(t\).
\end{lemma}

\begin{proof}
By \eqref{eq:lift} and \eqref{eq:small},
\(|Q_N(i d_N u)-iu|\le\delta/d_N\) for \(u\in\R\). Hence \eqref{eq:inverse}
gives
\[
 |W_{n,N+1}(t)-W_{n,N}(t)|
 \le\frac{\delta}{d_N}\prod_{j=n}^{N-1}\frac1{d_j-\delta}.
\]
Since \(d_j-\delta>8\) and \(d_N\ge d_n\), summing gives uniform
convergence and the first estimate in \eqref{eq:close}.
By \eqref{eq:inverse}, increasing \(t\) by \(2\pi\)
increases \(W_{n,N}(t)\) by \(2\pi i\). Also
\(P_n(W_{n,N}(t))=W_{n+1,N}(d_nt)\) for \(N>n\).
Passing to the limit gives \eqref{eq:transport}.

Differentiating the finite compositions gives
\[
 W_{n,N}'(t)=i\prod_{j=n}^{N-1}
 \left(1+\frac{\psi_j'(W_{j,N}(D_{n,j}t))}{d_j}\right)^{-1}.
\]
For fixed \(j\) the corresponding factor converges uniformly in \(t\),
since \(\psi_j'\) is periodic and uniformly continuous on \(S\).
The principal logarithm of this factor has modulus at most
\(2\delta/d_j\). As \(d_{j+1}>4d_j\), the sum of these bounds for
\(j\ge k\) is at most \(8\delta/(3d_k)\), independently of \(N\).
It follows that the derivatives converge uniformly and their limit is
\(W_n'\). Moreover,
\[
  |W_{n,N}'(t)-i|\le\exp\left(\frac{8\delta}{3d_n}\right)-1
  \le\frac{3\delta}{d_n}<\tfrac12,
\]
since \(\delta/d_n<1/90\). This proves the second estimate in \eqref{eq:close}.
\end{proof}

In particular, \(\Im W_n'(t)>1/2\), and the same holds for the finite
approximations. It follows from \eqref{eq:inverse} and
\eqref{eq:transport} that
\[
  \gamma_{n,N}(t)=x_ne^{W_{n,N}(t)},\qquad
  \gamma_n(t)=x_ne^{W_n(t)},\qquad t\in\R,
\]
are \(2\pi\)-periodic parametrisations of regular Jordan curves
\(\Gamma_{n,N}\) and \(\Gamma_n\), respectively. Indeed, in each case the argument
increases strictly by \(2\pi\) as \(t\) runs from \(0\) to \(2\pi\),
so each ray from the origin meets the curve just once. The curves
\(\Gamma_{n,N}\) are analytic and \(\Gamma_n\) is \(C^1\). Since \(Q_j(0)=0\) and \(Q_j\) is
real symmetric, \(W_n(0)=0\) and \(W_n(-t)=\overline{W_n(t)}\).
In particular, \(\gamma_n(0)=x_n\) and \(\Im W_n(\pi)=\pi\).
By \eqref{eq:lift} and \eqref{eq:transport},
\begin{equation}\label{eq:cover}
  f^{N-n}(\gamma_n(t))=\gamma_N(D_{n,N}t),\qquad
  f^{N-n}(\gamma_{n,N}(t))=x_Ne^{iD_{n,N}t}.
\end{equation}

\subsection{Identification of the fundamental loops}\label{subsec:loops}

Write \(\Omega_{n,N}\) and \(\Omega_n\) for the bounded complementary
components of \(\Gamma_{n,N}\) and \(\Gamma_n\), respectively.
By \eqref{eq:cover} and the maximum modulus principle,
\[
  \Gamma_{n,N}\subset E_{N-n}(x_n),\qquad
  \Omega_{n,N}\cap E_{N-n}(x_n)=\varnothing.
\]
For each fixed \(k\), all the curves with \(N\ge n+k\) therefore lie
in the closed set \(E_k(x_n)\). Passing to the limit and then taking
the intersection over \(k\) gives \(\Gamma_n\subset A_{x_n}(f)\).
Conversely, fix \(z\in\Omega_n\).
For all sufficiently large \(N\), the straight-line homotopy from
\(\gamma_n\) to \(\gamma_{n,N}\) avoids \(z\), by uniform convergence.
Thus the two curves have the same winding number about \(z\), so
\(z\in\Omega_{n,N}\). In particular, \(z\notin E_{N-n}(x_n)\) and
hence \(z\notin A_{x_n}(f)\). As \(0\in\Omega_n\) and its
boundary lies in \(A_{x_n}(f)\), \(\Omega_n\) is the component of
\(\C\setminus A_{x_n}(f)\) containing the origin.

In particular, \(\C\setminus A_R(f)\) has a bounded component.
It follows from \cite[Theorem~1.4]{RS12} that \(A_R(f)\), \(A(f)\)
and \(I(f)\) are spider's webs. We have also shown that
\(H_n=\Omega_n\) and \(L_n=\Gamma_n\). By \eqref{eq:cover},
\(f\colon L_n\to L_{n+1}\) is a covering of degree \(d_n\).
Since \(L_n\subset A_{x_n}(f)\), every \(z\in L_n\) satisfies
\(|z|\ge x_n\). By \eqref{eq:close} and \eqref{eq:tuned},
\[
  |z|\le x_n\exp(2\delta/d_n)<x_{n+1},
  \qquad z\in L_n,
\]
so, writing \(D(0,r)\) for the open disc of radius \(r\) centred at the
origin, we obtain
\[
  D(0,x_n)\subset H_n\subset\overline{H_n}
  \subset D(0,x_{n+1})\subset H_{n+1}.
\]
Thus the Jordan domains \(H_n\) exhaust \(\C\) and
\(L_n=\partial H_n\subset A_{x_n}(f)\subset A_R(f)\).

If \(z\in L_n\) and \(|z|=x_n\), then
\(|f(z)|\ge x_{n+1}=M(x_n,f)\). By \eqref{eq:orbit} and
Theorem~\ref{thm:LP}, \(x_n\) is the only maximum point on this circle.
Since \(\gamma_n(0)=x_n\), this is the unique point of minimum
modulus on \(L_n\).

If \(U\) were a multiply connected Fatou component, then by results of
Baker and Zheng \cite{Bak84,Zhe06} (see \cite[Lemmas~4.3 and~4.5]{RS12}),
\(\operatorname{dist}(0,f^k(U))\to\infty\) and, for all large \(k\),
\(f^k(U)\) would contain an annulus \(r_k<|z|<\rho_k\) with \(\rho_k/r_k\to\infty\).
Choose \(j\) least with \(|a_j|>r_k\). Since \(r_k\to\infty\), \eqref{eq:ratios} gives, for large \(k\),
\[
  r_k<|a_j|\le e^{2T+1}|a_{j-1}|\le e^{2T+1}r_k<\rho_k.
\]
Thus \(0=f(a_j)\in f^{k+1}(U)\), a contradiction.

Since \(f\) has no multiply connected Fatou components,
\(J(f)\), \(A_R(f)\cap J(f)\), \(A(f)\cap J(f)\) and \(I(f)\cap J(f)\)
are spider's webs by \cite[Theorem~1.5(a)]{RS12}. Also \(L_n\subset J(f)\)
by \cite[Lemma~7.2(f)]{RS12}. Thus \(\partial H_n=L_n\subset A_R(f)\cap J(f)\),
so the same Jordan domains \(H_n\) give the required exhaustion for all
seven sets in Theorem~\ref{thm:web}(a).

Finally, \(f\) has a real attracting fixed point. Recall that
\(\varepsilon=e^{-T}\). Since \(a_0=-1\), \(a_1=\varepsilon^{-2}\) and
\(\sum_{j\ge2}|w/(\varepsilon a_j)|=O(\varepsilon^3)\) uniformly for
\(|w|\le2\), we have
\[
 f(w/\varepsilon)=(1+w/\varepsilon)(1-\varepsilon w)
                  \bigl(1+O(\varepsilon^3)\bigr).
\]
Thus \(\chi(w):=f(w/\varepsilon)-w/\varepsilon
=1-w^2-\varepsilon w+O(\varepsilon^2)\) has opposite signs at \(1/2\)
and \(3/2\). A real zero \(w_*\) between them satisfies
\(w_*=1-\varepsilon/2+O(\varepsilon^2)\). By Cauchy's estimates,
\(\chi'(w_*)=-2w_*-\varepsilon+O(\varepsilon^2)\), so the fixed point
\(p=w_*/\varepsilon\) satisfies
\[
  p=e^T-\tfrac12+O(e^{-T}),\qquad
  f'(p)=1+\varepsilon\chi'(w_*)=1-2\varepsilon+O(\varepsilon^2)\in(0,1).
\]
In particular, \(F(f)\ne\varnothing\). Since \(0<p<x_0\) and
\(L_0\subset J(f)\), the immediate basin of \(p\) lies in \(H_0\).
It is therefore bounded and, as shown above, simply connected.

\subsection{Intersections with the maximum half-arcs}\label{subsec:intersections}

Fix \(n\ge0\) and write \(z=x_ne^{s+i\theta}\). For \(N>n\),
\(\Gamma_{n,N}\subset\partial E_{N-n}(x_n)\) by \eqref{eq:cover}
and the open mapping theorem. Since every point of the orbit of \(x_n\)
is a junction point, Proposition~\ref{prop:contact} with \(R\) replaced
by \(x_n\) gives four-point contact of \(\Gamma_{n,N}\) with \(s=0\)
at \(x_n\).

The angular coordinate is regular on \(L_n\), so locally \(s=b_n(\theta)\)
with \(b_n\) of class \(C^1\). By real symmetry \(b_n\) is even, and at
the minimum \(b_n(0)=b_n'(0)=0\).
We shall prove that
\begin{equation}\label{eq:oscillation}
  \liminf_{\theta\to0^+}\frac{b_n(\theta)}{\theta^2}=0,\qquad
  \limsup_{\theta\to0^+}\frac{b_n(\theta)}{\theta^2}=\infty.
\end{equation}
Since \(b_n(\theta)=o(\theta)\), on \(L_n\) we have
\((|z|-x_n)/|z-x_n|^2\sim b_n(\theta)/(x_n\theta^2)\) as \(\theta\to0\).

For \(j\ge n\) put \(D_j=D_{n,j}\) and write
\[
  W_j(D_jt)=s_j(t)+i\theta_j(t),\qquad
  \Delta_j(\theta)=-\Re P_j(i\theta)
  =\tfrac12\bigl(\Phi_{x_j}(1)-\Phi_{x_j}(\cos\theta)\bigr).
\]
Here \(s_j(t)\ge0\) since \(\gamma_j(D_jt)\in A_{x_j}(f)\), and
\(\Delta_j(\theta)\) measures the loss in \(\log|f|\) at angle \(\theta\)
on the circle of radius \(x_j\).

\begin{figure}[H]
\centering
\begin{tikzpicture}[x=1cm,y=1cm,font=\small,line cap=round]
  \definecolor{loopcurve}{RGB}{151,49,59}
  \definecolor{arc}{RGB}{26,82,132}
  \draw[->,thin,black!65] (-.15,0) -- (12.55,0) node[right] {\(\theta\)};
  \draw[->,thin,black!65] (0,-.08) -- (0,2.38) node[right] {\(s\)};
  \draw[densely dotted] (4,0) -- (4,.94) (8,0) -- (8,.26);
  \node[below] at (4,0) {\(\theta_n(\tau_N)\)};
  \node[below] at (8,0) {\(\theta_n(\tau_N')\)};
  \draw[arc,thick,dashed] (0,0) parabola (10,1.50)
    node[right] {maximum half-arc};
  \draw[loopcurve,line width=1pt] (0,0)
    .. controls (1,0) and (1.19,.33) .. (1.95,.33)
    .. controls (2.45,.33) and (2.48,.058) .. (2.85,.058)
    .. controls (3.32,.058) and (3.38,.94) .. (4,.94)
    .. controls (5.19,.94) and (6.2,.26) .. (8,.26)
    .. controls (8.95,.26) and (9.27,2.12) .. (10,2.12)
    node[right] {\(L_n\)};
  \fill (0,0) circle (1.4pt) node[below left] {\(x_n\)};
  \fill[loopcurve] (4,.94) circle (1.7pt) (8,.26) circle (1.7pt);
\end{tikzpicture}
\caption{Sketch near \(x_n\) in logarithmic coordinates, with scales
exaggerated. The marked points on \(L_n\) lie on opposite sides of the
upper maximum half-arc.}
\label{fig:oscillation}
\end{figure}
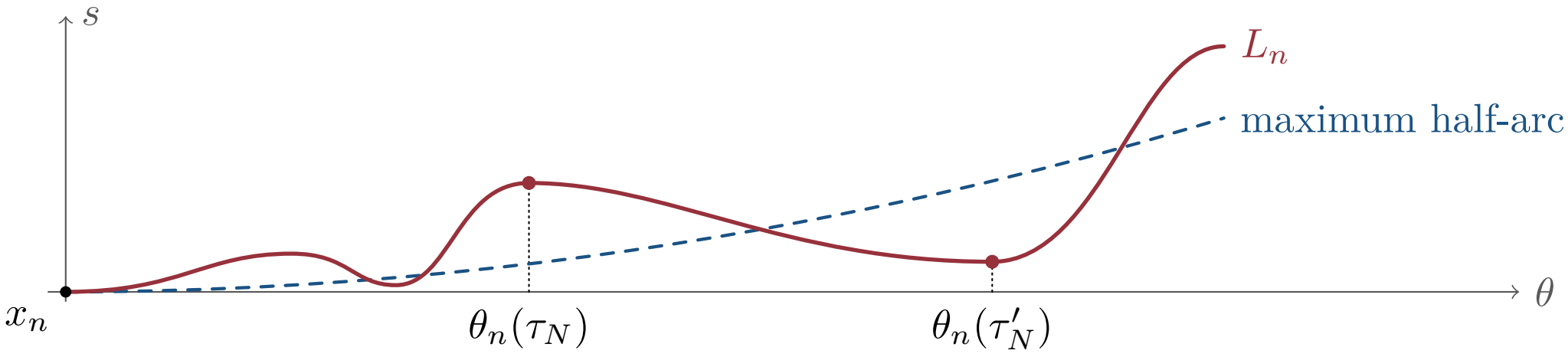

For each \(N>n\) we choose \(\tau_N\) and \(\tau_N'\) so that
\(f^{N-n}\) maps \(\gamma_n(\tau_N)\) to the negative real axis and
\(\gamma_n(\tau_N')\) to \(x_N\) (see Figure~\ref{fig:oscillation}).
We shall express \(s_n(t)\) as a weighted sum of losses along the orbit.
At \(t=\tau_N\) the loss at step \(N\) alone forces \(s_n(t)/t^2\)
to tend to infinity. At \(t=\tau_N'\) all losses from step \(N\)
onwards vanish and the quotient tends to zero.

We write \(u\asymp v\) when the two quantities bound one another up
to positive constants independent of \(j\), \(N\) and the angles.
By \eqref{eq:phidd} and \eqref{eq:nearest}, for \(-1\le c\le1\),
\[
  -\Phi_{x_j}''(c)
  =4\sum_i\frac{r_{i,j}^2}{(1+r_{i,j}^2-2r_{i,j}c)^2}
  \asymp\varepsilon^2.
\]
Indeed, the denominators are bounded above and away from zero,
and the two nearest zeros alone give the lower bound. Since
\(\Phi_{x_j}'(1)=2x_jh_f'(x_j)=0\) by \eqref{eq:endpoints} and
\eqref{eq:orbit}, integrating twice from \(c=1\) gives
\begin{equation}\label{eq:loss}
  \Delta_j(\theta)\asymp\varepsilon^2(1-\cos\theta)^2.
\end{equation}

For fixed \(t\), write \(s_j=s_j(t)\) and \(\theta_j=\theta_j(t)\).
Integrating \(\Re P_j'\) from \(i\theta_j\) to \(s_j+i\theta_j\) and using
\eqref{eq:small} and \eqref{eq:transport}, we obtain
\[
  s_{j+1}=(d_j+\eta_j(t))s_j-\Delta_j(\theta_j),
  \qquad |\eta_j(t)|\le\delta,
\]
where \(\eta_j(t)=\int_0^1\Re\psi_j'(u s_j+i\theta_j)\,du\). Put
\(B_j(t)=\prod_{k=n}^{j-1}(d_k+\eta_k(t))\), with \(B_n(t)=1\).
Since \(\sum_{k\ge n}\delta/d_k<\infty\), we have \(B_j(t)\asymp D_j\)
uniformly in \(t\). Thus
\[
  \frac{s_j}{B_j(t)}-\frac{s_{j+1}}{B_{j+1}(t)}
    =\frac{\Delta_j(\theta_j)}{B_{j+1}(t)}.
\]
Since \(s_j(t)\) is bounded and \(B_j(t)\to\infty\), summing gives
\begin{equation}\label{eq:sum}
  s_n(t)=\sum_{j=n}^{\infty}
        \frac{\Delta_j(\theta_j(t))}{B_{j+1}(t)}.
\end{equation}
Every summand is non-negative.

To compare the two quotients we use \eqref{eq:degrees}, which gives
\begin{equation}\label{eq:growth}
  \frac{D_N}{d_N}
  =\frac{2^{N-n}}{d_n}\prod_{j=n}^{N-1}(1+d_j^{-2})^{-1}
  \asymp \frac{2^{N-n}}{d_n}.
\end{equation}
First take \(\tau_N=\pi/D_N\). Then
\(\theta_N(\tau_N)=\Im W_N(\pi)=\pi\), so \eqref{eq:cover} gives
\(f^{N-n}(\gamma_n(\tau_N))=\gamma_N(\pi)<0\). By \eqref{eq:loss} the loss at this step is
comparable to \(\varepsilon^2\). Keeping just this term in
\eqref{eq:sum} and using \(B_{N+1}(\tau_N)\asymp D_Nd_N\) gives, for some \(c_0>0\),
\[
  \frac{s_n(\tau_N)}{\tau_N^2}\ge c_0\varepsilon^2\frac{D_N}{d_N}
  \longrightarrow\infty.
\]

Next take \(\tau_N'=2\pi/D_N\). The corresponding point maps to \(x_N\)
under \(f^{N-n}\), so all the terms of \eqref{eq:sum} with \(j\ge N\)
vanish. Since \(W_j(0)=0\) and \(|W_j'|<2\), we have
\(|\theta_j(\tau_N')|\le 2D_j\tau_N'\).
Now \(1-\cos u\le u^2/2\), so \eqref{eq:loss} bounds the \(j\)th loss
by a constant times \(\varepsilon^2(D_j\tau_N')^4\).
As \(B_{j+1}(\tau_N')\asymp D_jd_j\), we obtain, for some \(C_1,C_2>0\),
\[
  \frac{s_n(\tau_N')}{(\tau_N')^2}
  \le \frac{C_1\varepsilon^2}{D_N^2}
       \sum_{j=n}^{N-1}\frac{D_j^3}{d_j}
  \le C_2\varepsilon^2\frac{D_{N-1}}{d_{N-1}^3}
  \longrightarrow0.
\]
Successive summands have ratio \(d_j^4/d_{j+1}\ge d_j^2\), so the last
term dominates. The limit follows from \eqref{eq:growth} and \(d_{j+1}>4d_j\).
Since \(s_n(t)=b_n(\theta_n(t))\) near zero and
\(\theta_n(t)/t\to\theta_n'(0)>0\), this proves \eqref{eq:oscillation}.

\smallskip
\noindent\textit{Four-point contact in the limit.}
The sum in the estimate at \(\tau_N'\) also describes the contact of
\(\Gamma_{n,N}\) with \(s=0\). Write its local graph as
\(s=c_{n,N}\theta^4+O_{n,N}(\theta^6)\). Put \(p_j=P_j'(0)\).
Since \(P_j''(0)=0\), iterating the fourth derivative formula in the
proof of Proposition~\ref{prop:contact} gives
\[
 c_{n,N}=-\frac1{24}\sum_{j=n}^{N-1}\frac{P_j^{(4)}(0)}{p_j}
             \prod_{k=n}^{j-1}p_k^3
 \asymp\varepsilon^2\sum_{j=n}^{N-1}\frac{D_j^3}{d_j}
 \longrightarrow\infty.
\]
Indeed, \(p_j=d_j+O(\delta)\) by \eqref{eq:small}, so
\(\prod_{k=n}^{j-1}p_k\asymp D_j\), and
\(-P_j^{(4)}(0)=-\tfrac32\Phi_{x_j}''(1)\asymp\varepsilon^2\).
For each fixed \(N\), the inclusion \(L_n\subset E_{N-n}(x_n)\) gives
\(\liminf_{\theta\to0}b_n(\theta)/\theta^4\ge c_{n,N}\).
Thus \(b_n(\theta)/\theta^4\to\infty\), while on the quadratic scale
we have the oscillation in \eqref{eq:oscillation}.

\begin{proof}[Proof of the intersection assertion in Theorem~\textup{\ref{thm:web}(d)}]
In Lemma~\ref{lem:local} take \(a=x_n\) and write \(s\) for \(t\).
By \eqref{eq:AB}, \eqref{eq:orbit} and \eqref{eq:taylorep},
\(A=-2x_n^2h_f''(x_n)>0\) and \(B=3\Phi_{x_n}''(1)<0\).
The two non-real maximum half-arcs form the curve
\[
  s=-\frac{B}{6A}\theta^2+O(\theta^4).
\]
Since \(-B/(6A)>0\), for large \(N\) the points of \(L_n\) at
\(\tau_N\) and \(\tau_N'\) lie on opposite sides of the upper half-arc.
Hence \(L_n\) meets it between these parameters. The intervals
\([\tau_N,\tau_N']\) tend to zero and are disjoint since \(\tau_{N+1}'<\tau_N\).
The intersections therefore accumulate at \(x_n\). Conjugation gives
the result for the lower half-arc.
\end{proof}

\subsection{Maximally fast escaping points on the loops}\label{subsec:maximal}

\begin{corollary}\label{cor:maximal}
For each \(n\ge0\),
\[
  A'(f)\cap L_n=\{z\in L_n:f^m(z)=x_{n+m}\textup{ for some }m\ge0\}.
\]
This set is countable and dense in \(L_n\).
\end{corollary}

\begin{proof}
Every point which eventually maps to some \(x_j\) belongs to \(A'(f)\)
by \eqref{eq:orbit}. Conversely, suppose that \(\gamma_n(t)\in A'(f)\),
and use the notation of the preceding subsection. For all sufficiently
large \(j\), the point \(\gamma_j(D_jt)\) lies in \(\M(f)\). Since
\(\psi_j(0)=0\), \eqref{eq:small} gives \(|\psi_j(s)|\le\delta s\)
for \(0\le s\le1\). Thus
\[
  s_{j+1}=\log\frac{M(x_je^{s_j},f)}{x_{j+1}}
  \ge \Re P_j(s_j)\ge(d_j-\delta)s_j.
\]
Since \(d_j-\delta>8\) and \(s_j\) is bounded, \(s_j=0\) for all large \(j\).
Thus \(\gamma_j(D_jt)=x_j\) by uniqueness of the minimum.
By \eqref{eq:cover}, the parameters of points eventually landing on this
orbit are \(t=2\pi k/D_{n,j}\), \(k\in\mathbb Z\), \(j\ge n\).
They form a countable dense set since \(D_{n,j}\to\infty\).
\end{proof}

Thus \(\gamma_n(\tau_N')\in A'(f)\), whereas \(\gamma_n(\tau_N)\notin A'(f)\)
since \(D_j\tau_N\equiv\pi\pmod{2\pi}\) for \(j\ge N\) by oddness of the \(d_j\).

\begin{proof}[Completion of the proof of Theorem~\textup{\ref{thm:web}(d)}]
Suppose that \(L_n\) contains a non-degenerate regular \(C^2\) subarc.
By Corollary~\ref{cor:maximal}, \(f^{j-n}\) maps a point of its relative
interior to \(x_j\) for some \(j\ge n\). By \eqref{eq:lift}
and \eqref{eq:small}, \(f\) is locally conformal on each loop. Thus
\(L_j\) contains a regular \(C^2\) arc through \(x_j\). Its vertical tangent makes
the angle a regular local parameter, so \(b_j\) is \(C^2\) near zero.
As \(b_j(0)=b_j'(0)=0\), this gives a finite limit for
\(b_j(\theta)/\theta^2\), contrary to \eqref{eq:oscillation}.
\end{proof}

%% file: references.tex
\medskip
\noindent\textbf{AI disclosure.} The authors used OpenAI's ChatGPT (GPT-5 series) and Codex (\mbox{GPT-6.3}) to explore
mathematical arguments, to assist in drafting, checking and revising
the manuscript, and to generate Figures~\ref{fig:cubics}--\ref{fig:oscillation}.
The authors take full responsibility for the mathematical arguments and
the contents of the paper.